\documentclass[12pt]{amsart}

\usepackage{comment}
\usepackage{amsmath}
\usepackage{amsfonts,mathtools,upgreek}
\usepackage{amssymb,color}

\usepackage{esint}

\usepackage{tikz}
\usepackage{enumitem}
\usepackage[hidelinks, hypertexnames=false]{hyperref}
\usepackage{thmtools}
\usepackage{url}
\numberwithin{equation}{section}

\allowdisplaybreaks

\newtheorem{theorem}{Theorem}[section]
\newtheorem{lemma}[theorem]{Lemma}
\newtheorem{corollary}[theorem]{Corollary}
\newtheorem{proposition}[theorem]{Proposition}

\theoremstyle{definition}
\newtheorem{definition}[lemma]{Definition}

\usepackage[a4paper, hmargin={2cm,2cm},vmargin={3cm,2.5cm}]{geometry}

\newcommand{\N}{\mathbb{N}}

\newcommand{\C}{\mathbb{C}}
\newcommand{\E}{\mathbb{E}}
\newcommand{\R}{\mathbb{R}}
\renewcommand{\S}{\mathbb{S}}

\newcommand{\zz}{\mathcal{Z}}

\newcommand{\si}{\widehat{S}^{\mathrm{SDW}}}
\newcommand{\dd}{\mathrm{d}}

\DeclareMathOperator{\vv}{Var}
\DeclareMathOperator{\tr}{tr}

\theoremstyle{definition}
\newtheorem{remark}{Remark}[section]
\newtheorem*{heu}{Heuristics}

\title{Sample rates for covariance estimation on the sphere}
\author[F. Marceca]{Felipe Marceca}
\address[F. M.]{Department of Mathematics, University College London \\
	 Gower Street \\
	London WC1E 6BT, UK}
\email{f.marceca@ucl.ac.uk}

\author[J. L. Romero]{Jos\'e Luis Romero}
\address[J. L. R.]{Faculty of Mathematics \\
	University of Vienna \\
	Oskar-Morgenstern-Platz 1 \\
	1090 Vienna, Austria \\and
	Acoustics Research Institute\\ Austrian Academy of Sciences\\Dominikanerbastei 16, 1010 Vienna,  Austria}
\email{jose.luis.romero@univie.ac.at}

\author[M. Speckbacher]{Michael Speckbacher}

\address[M. S.]{ 
	Acoustics Research Institute\\ Austrian Academy of Sciences\\ Dominikanerbastei 16, 1010 Vienna,  Austria}
\email{michael.speckbacher@oeaw.ac.at}
\date{}

\begin{document}

\begin{abstract}
We study the problem of estimating the covariance of a rotation-invariant Gaussian process on the sphere from a single observation taken on a restricted observation domain. Importantly, we consider domains with potentially intricate geometry, as needed in applications to geophysics. We find precise minimax rates for the estimation of spherical spectral coefficients depending on the spectral regularity (moderately colored spectra) and the geometry of the acquisition domain. Specifically, we identify different regimes depending on whether the domain contains pairs of points realizing all possible distances on the sphere.

We also find that optimal minimax rates are achieved by appropriately calibrating the 
Simons--Dahlen--Wieczorek multi-taper estimator, which is the estimator preferred by practitioners. The number of estimation tapers in the resulting calibration rule lies below the so-called Shannon-number (supporting the practice of short multi-tapering).

To prove the results, we develop precise non-asymptotic estimates for the eigenvalues of   concentration operators, which quantify the extent to which functions with bounded spherical harmonic degree can be concentrated on a given spherical domain.
\end{abstract}

\maketitle

\section{Introduction and results}
\subsection{Risk-rates for covariance estimation from partial observations}
We consider a real-valued zero mean isotropic Gaussian process $X$ on the sphere $\S^2\subset\mathbb{R}^3$. This means that
the covariance of the process takes the form
\begin{align}\label{eq_intro_cov}
\mathrm{Cov}(X(w),X(w'))=\E[X(w)X(w')]=C(d(w, w')),
\end{align}
for some function $C:[0,\pi]\to \R$, where $d(w,w')=\arccos(w\cdot w')$ denotes the geodesic distance on the sphere \cite[Chapter 5]{MR2840154}.

We study the problem of estimating the covariance of $X$ given one observation of $X$ on a domain $\Omega \subset \S^2$ (single-shot spectral estimation). This problem is ubiquitous in many fields of applications, notably in climate research and geophysics \cite{MR2840154,sidawi06,hasi12}. What makes the problem particularly challenging is the possibly intricate geometry of the acquisition domain, which may, for example, represent a geographic region \cite{sidawi06,hasi12,SimonsVanDerHilstZuber2003,SimonsZuberKorenaga2000}.

To describe the estimation goals, let $Y_l^m$,
$l \geq 0, -l \leq m \leq l$, denote the \emph{real} spherical harmonics. The isotropy and Gaussianity conditions imply that 
\begin{align}\label{eq_intro_sp}
X\sim\sum_{l=0}^\infty \sum_{m=-l}^l Z^m_l Y_l^m
\end{align}
where the $Z_l^m$ are independent, zero mean Gaussian random variables with $\text{Var}(Z_l^m)=S_{l}$ only depending on the \emph{spherical degree} $l$ (see \cite[Chapter 6]{MR2840154}). The spectral density $S=\{S_l: l \geq 0\}$ determines the covariance function $C$ as
\begin{align}\label{eq_intro_C}
C(d(w,w'))=\sum_{l=0}^\infty \frac{2l+1}{4\pi}S_{l} P_l(w\cdot w'),
\end{align}
where $P_l$ is the Legendre polynomial of degree $l$. (If $\sum_l(2l+1)S_l=\infty$, $X$ should be understood as a generalized process, cf. \cite[Chapter 3]{GeVi}.) While the accurate estimation of a single spectral coefficient $S_l$ from one realization of $X$ may be impossible, the estimation task is expected to be feasible as $l$ grows \cite{marinucci2010}. Intuitively, the low-frequency coefficients $S_l$ correspond to a smooth background profile of $C$, while the high-frequency components correspond to salient features such as spikes  that are clearly observable from data. 

To model the frequency profile of the covariance $C$, we consider the class of \emph{moderately colored} spectral densities:
\begin{equation}
\label{eq_reg}
\begin{aligned}
\mathcal{F}_\beta(M) 
&= \{S\,:\,|S_{l+1} - S_l| \leq M (l+1)^{-\beta},
\mbox{ and } S_l \leq M \mbox{ for all } l\geq 0\},
& 0\leq\beta &\leq 1,
\\
\mathcal{F}_\beta(M) 
&= \{S\,:\,|S_{l+1} - S_l| \leq M (l+1)^{-\beta}
\mbox{ for all } l\geq 0, \mbox{ and } S_l \to 0\},
& \beta &>1.
\end{aligned}
\end{equation}
These are spherical analogues of the smoothness classes used in stationary covariance estimation in Euclidean contexts \cite{carezh13} and the Bickel--Levina covariance classes
\cite{MR2387969, MR2676885}. For $\beta>1$, the canonical example of a spectral density in $\mathcal{F}_\beta(M)$ is $S_l=(l+1)^{-\beta+1}$. In cosmology, it is usual to analyze the whitened spectrum $\tfrac{l(l+1)}{2\pi} S_l$ associated to the cosmic microwave background and to treat it as moderately varying on $l$ \cite{dasi08}, which corresponds to $S \in \mathcal{F}_{2}(M)$. \footnote{For some $S\in\mathcal{F}_\beta(M)$, $X$ is a
generalized Gaussian process 
without pointwise values
and we interpret the covariance \eqref{eq_intro_cov} distributionally. Since $S$ is bounded, $X$ extends to $L^2(\mathbb{S}^2)$ in the mean-square sense, so that its restriction to $\Omega$ is well defined by
$(\chi_\Omega X)(f)=X(\chi_\Omega f)$.}

Our first result identifies the minimax risk rates for spherical covariance estimation in terms of the spectral coloring parameter. Observations are made only on a domain $\Omega \subset \S^2$, which can be any spherical cap, or, more generally have a intricate non-convex geometry, as is often the case in geophysics. We call these domains admissible --- cf. Section \ref{sec_omega}.

\begin{theorem}[Minimax rates with partial observations, case I]\label{th_1}
Let $\beta > 1/2$ and suppose that the domain $\Omega \subset \S^2$ 
is admissible in the sense
of Section \ref{sec_omega}. The minimax risk of estimating the spectral coefficient $S_l$ over the class of Gaussian, zero mean isotropic processes with spectral density in $\mathcal{F}_\beta(M)$ satisfies
\begin{align}\label{eq_th1}
\inf_{\widehat{S}_l} \sup_{S \in \mathcal{F}_\beta(M)}
\mathbb{E}\Big[ \big|S_l - \widehat{S}_l|^2 \Big]\asymp 
\begin{cases}
l^{-\tfrac23-\tfrac23\beta} & \mbox{if }\tfrac12<\beta\leq 1
\\
l^{\tfrac23-2\beta} & \mbox{if }1 \leq \beta <\infty
\end{cases}.
\end{align}
(The implied constants are of the form $C_{\Omega,\beta} M^2$, where $C_{\Omega,\beta}$ depends on $\Omega$ and $\beta$.)
\end{theorem}

\begin{heu}
\makeatletter\def\@currentlabel{Heuristics}\makeatother\label{heur}
To understand Theorem \ref{th_1}, consider the following heuristic. Suppose that $M=1$ and $X$ is observed on the whole sphere. Then one can compute (empirical) spherical coefficients giving the $\chi^2$ estimator
$\widehat{S_l} = \tfrac{1}{2l+1} \sum_{m=-l}^l |Z^m_l|^2$, which has variance 
$\approx S_l^2 l^{-1} \lesssim
\min\{l^{-1},l^{1-2\beta}\}$,
since $S \in \mathcal{F}_\beta(1)$ implies $S_l \lesssim l^{1-\beta}$. Using  the moderate variation (coloring) of $S_l$ again, we can further average several such estimators $\widehat{S}_{n}$ with $n$ close to $l$, say $l-L \leq n \leq l+L$. By moderate variation, $|S_{l} - S_{n}| \lesssim l^{-\beta} L$, so an estimate for $S_{n}$ is informative about $S_l$ if $l^{-\beta} L \lesssim \min\{l^{-1/2},l^{1/2-\beta}\}$, that is, if $L \lesssim \min\{l^{\beta-1/2},l^{1/2}\}$. This shows why we expect a regime change at $\beta=1$. Moreover, the estimator
$\widehat{S}_{l,L} := \tfrac{1}{2L+1}\sum_{n=l-L}^{l+L} \widehat{S}_{n}$ has bias $\lesssim L l^{-\beta}$, by moderate variation and thus
$\mathrm{MSE} \lesssim L^2 l^{-2\beta} + \tfrac{1}{2L+1} { \min\{l^{-1},l^{1-2\beta}\}}$. Optimizing over $L\ge 0$ gives the rates in \eqref{eq_th1}.
\end{heu}
\emph{Remarkably, we are able to establish the same rates  when observations are limited to an acquisition domain $\Omega$ with possibly intricate geometry}. In fact, as we shall see, the optimal rates are achieved by the estimator preferred by practitioners, as long as its parameters are calibrated appropriately. 

We now consider the case $0<\beta\le 1/2$. In this case, the previous heuristic reasoning suggests a minimax rate of $\approx 1/l$ (taking $L = 0$). As it turns out, that heuristic is correct, as long as the acquisition domain $\Omega$ is sufficiently rich, while, for more limited domains, we get a different minimax rate. The property determining the phase-transition is whether samples $X(w), X(w')$ with $w,w' \in \Omega$ provide all possible distances in \eqref{eq_intro_cov}, and whether this data is rich enough in a measure theoretic sense. Notably, this is the case when $\Omega$ contains a neighborhood of a great circle. A more refined sufficient condition describing the richness of a domain $\Omega$ is described as follows. For an angle $\theta$, let us consider the \emph{autocorrelation density}
\[f_\Omega(\cos \theta)=4\pi \cdot \tfrac{\sigma}{4\pi}\otimes\tfrac{\sigma}{4\pi}\big(x,y\in\Omega \big|\langle x,y\rangle=\cos\theta\big)=\int_\Omega \frac{\mathcal{H}^1\left(\Omega\cap\partial C_\theta (x)\right)}{\mathcal{H}^1\left(\partial C_\theta (x)\right)} d\sigma(x),\]
where $C_\theta (x)$ is the polar cap   centered at $x$ with polar angle $\theta$, $\mathcal{H}^1$ is the one-dimensional Hausdorff measure (length measure), and $\sigma$ is the surface measure on the sphere (see \eqref{eq:autoc}). We say $\Omega$ is $\varepsilon$-\emph{distance thick} for some $\varepsilon>0$ if 
\[\inf_{t\in(-1,1)} f_\Omega(t)\ge \varepsilon.\]
On the other hand, we call a domain $\Omega$ \emph{distance deficient} if 
\begin{align}
\max\{d(w,w'):\, w,w' \in \Omega\} < \pi.
\end{align}
The importance of the distribution of observable distances has long been recognized in the
cosmology literature \cite{szapudi2001,camphuis2022}.
Our second main result quantifies the impact of this
distribution on the minimax risk.
\begin{theorem}[Minimax rates with partial observations, case II]\label{th_2}
Let $0 < \beta \leq \tfrac12$, $\varepsilon>0$, and $\Omega \subset \S^2$ a compact domain. The minimax risk of estimating the spectral coefficient $S_l$ over the class of Gaussian, zero mean isotropic processes with spectral density in $\mathcal{F}_\beta(M)$ satisfies
\begin{align}\label{eq_th2}
\inf_{\widehat{S}_l} \sup_{S \in \mathcal{F}_\beta(M)}
\mathbb{E} \Big[\big|S_l - \widehat{S}_l|^2 \Big]
\begin{cases}
{  \asymp_\varepsilon l^{-1}} & \mbox{if $\Omega$ is $\varepsilon$-distance thick}
\\
\lesssim l^{-2\beta} \log^{10}(l) & \mbox{if $\Omega$ is admissible (see Section \ref{sec_omega})}
\\
\gtrsim l^{-2\beta} & \mbox{if $\Omega$ is distance deficient}
\end{cases}.
\end{align}
(The implied constants are of the form $C_{\Omega,\beta} M^2$, where $C_{\Omega,\beta}$ depends on $\Omega$ and $\beta$ and in the first case also on $\varepsilon$.)
\end{theorem}
For admissible distance deficient domains, \eqref{eq_th2} provides, up to a logarithmic factor, the rate $l^{-2\beta}$, which we conjecture to be exactly correct. 
Again, as we shall see, for most domains of practical interest,
the (almost optimal) minimax rate is achieved by the estimator preferred by practitioners, as long as its parameters are adequately calibrated. While Theorem \ref{th_2} covers a great number of domains of practical interest, there are also domains that are admissible and neither distance deficient nor $\varepsilon$-thick. We expect that many of these domains also attain a minimax rate of $\approx 1/l$, but we felt that these technical details were not interesting enough for this article.

\subsection{The Simons--Dahlen--Wieczorek multi-taper}
The estimation procedure described above in \ref{heur} requires access to $X$ on the whole sphere, so as to compute the spherical harmonic coefficients
$\int_{\S^2} X(w) Y_{l}^m(w) \, d\sigma(w)$, where $\sigma$ is the surface measure. For limited observation domains, the challenge lies in optimally leveraging the available samples $X(w), w\in\Omega$, to obtain spectral information. For simple acquisition domains, one may consider a domain segmentation strategy similar to the 
Bartlett--Welch method for time-series. However, this approach becomes impractical as soon as the acquisition geometry is slightly complex. In a landmark 
set of contributions \cite{sidawi06,wie-sim,dasi08}, Simons, Dahlen and Wieczorek introduced a data masking method (tapering), where the masks $h: \S^2 \to \mathbb{C}$
are obtained by solving a \emph{spatio-spectral optimization problem}:
given a \emph{bandwidth} parameter $L\in\N$, masks supported on $\Omega$ are selected by optimizing their spherical harmonic profile within the target bandwidth:
\begin{align}\label{eq_intro_sp_problem}
\mathrm{Maximize }\ \
\sum_{l=0}^L \sum_{m=-l}^l \Big| \int_{\Omega} h(w) Y_{l}^m(w)\,d\sigma(w)
\Big|^2\ \ 
\mbox{ subject to: }\ \ 
\begin{cases}
h(w) = 0,\,\,w \not\in \Omega
\\
\int_\Omega |h(w)|^2\,d\sigma(w) = 1
\end{cases}.
\end{align}
To investigate the least-square problem \eqref{eq_intro_sp_problem}, one considers the \emph{spatio-spectral} concentration operator $T_{\Omega,L}$:
\begin{align}\label{eq_intro_locop}
T_{\Omega,L}f(w)=\chi_\Omega (w)\sum_{n=0}^L\sum_{m=-n}^n
\int_{\Omega} f(w') Y_n^m(w')\, d\sigma(w')\,
Y_n^m(w),
\qquad f\in L^2(\S^2),
\end{align}
where $\chi_\Omega$ is the indicator functions of $\Omega$. The real-valued orthonormal eigenfunctions of $T_{\Omega,L}$, $\{h_k: k \geq 1\}$, ordered so that the corresponding eigenvalues decrease, are known as the \emph{spherical Slepian tapers}. The first eigenfunction $h_1$ solves \eqref{eq_intro_sp_problem}, while each $h_k$ solves \eqref{eq_intro_sp_problem} among functions $h$ that are orthogonal to $h_1, \ldots, h_{k-1}$. The concentration operator $T_{\Omega,L}$ has rank at most $(L+1)^2$ since it involves projecting onto the span of the spherical harmonics of degree up to $L$.

The Simons--Dahlen--Wieczorek (SDW) multi-taper estimator is inspired by Thomson's multi-taper estimator \cite{tho82} for spectral estimation of time-series. It is specified by choosing a bandwidth parameter $L\in\N$, and, in addition, a
\emph{tapering cut-off parameter} $1\le K\le (L+1)^2$:
\begin{align}\label{eq_sdw_estim}
\si_l=
\si_l(L,K)
= \frac{1}{K}\sum_{k=1}^K \frac{4\pi}{2l+1}\sum_{m=-l}^l \Big|\int_{\S^2}X(w)h_k(w)Y_l^m(w)\,d\sigma(w)\Big|^2.
\end{align}
Our next result describes the performance of the SDW estimator \emph{for any admissible choice of its parameters} and allows us to identify an optimal calibration for each spectral model.
\begin{theorem}[Optimally calibrated SDW multi-taper achieves minimax rates]\label{th_3}
Let $\Omega \subset \S^2$ be an admissible domain, $S \in \mathcal{F}_\beta(M)$, $L\in\N$, $l\ge 2L$ and $1\le K\le (L+1)^2$. Then the Simons--Dahlen--Wieczorek estimator satisfies 
\begin{align*}
    \emph{MSE}&\big(\si_l\big) 
 \lesssim 
    M^2 \Big[\tfrac{|\Omega|L^3}{K^2}\min\{l^{-1},l^{1-2\beta}\}+L^2l^{-2\beta}+lC^2L^2\exp\Big(-\tfrac{2}{(CL)^{1/3}}\Big({\tfrac{(L+1)^2|\Omega|}{4\pi}- K}\Big)^{1/3}\Big)\Big],
\end{align*}
where $C=C(\Omega)$ is a constant that depends on the geometry of $\Omega$ and the implied constant depends on $\beta$.

In particular, the parameter calibration 
\begin{align}\label{eq_th3_cal}
    L\simeq \begin{cases}
         \log(l)^5 & \text{ if } 0<\beta\le \frac{1}{2}
        \\   l^{(2\beta-1)/3} & \text{ if } \frac{1}{2}< \beta\le 1 
        \\  l^{1/3} & \text{ if } 1< \beta
    \end{cases},
    \qquad \text{and}\qquad \frac{(L+1)^2|\Omega|}{4\pi}-K\simeq L\log(l)^4,
\end{align}
gives the (almost) optimal rates
\begin{align}\label{eq_th3_mse_opt}
    \emph{MSE}\big(\si_l\big) 
 &\lesssim \,
\begin{cases}
           l^{-2\beta} \log(l)^{10}
          & \text{ if } 0<\beta\le \frac{1}{2}
        \\ l^{-\tfrac{2}{3}-\tfrac{2}{3}\beta} & \text{ if } \frac{1}{2}< \beta\le 1 
        \\ l^{\tfrac{2}{3}-2\beta} & \text{ if } 1< \beta
    \end{cases},
\end{align}
valid for $l\ge l_0(\Omega,\beta)$. (The constant implied in \eqref{eq_th3_mse_opt} is $C_{\Omega,\beta} M^2$, where $C_{\Omega,\beta}$ depends on $\Omega$ and $\beta$ --- see Theorem \ref{th_3_plus} for a more detailed quantification.)
\end{theorem}
As with Theorems \ref{th_1} and \ref{th_2}, Theorem \ref{th_3} allows for acquisition domains $\Omega$ with intricate geometry, as needed in applications \cite{sidawi06,hasi12}. The constant $C(\Omega)$ in Theorem \ref{th_3} is related to the perimeter and boundary regularity of $\Omega$ (see Theorem \ref{th_3_plus} for a quantitative restatement and Section \ref{sec_omega} for a discussion on admissible sets).

Comparing \eqref{eq_th3_mse_opt} to Theorems \ref{th_1} and \ref{th_2} we see that, when properly calibrated, \emph{the Simons--Dahlen--Wieczorek (SDW) multi-taper estimator achieves optimal sample rates} for moderately colored densities with parameter $\beta > 1/2$, while, for $0<\beta\le 1/2$
and most domains of practical interest, they are at most a polylogarithmic factor away from optimality. (Indeed, in most applications in geophysics, domains are distance deficient.)

\subsubsection{The optimal calibration and the Shannon number}

The calibration rule \eqref{eq_th3_cal} relates the estimator's bandwidth to the target spherical degree. While conceptually important, we note that the direct implementation of this rule with \eqref{eq_sdw_estim} may lead to demanding computations for large $l$. As we discuss in Section \ref{sec_variant}, the prescribed bandwidth calibration can also be  implemented in a tractable fashion
through certain computational shortcuts while maintaining minimax optimality.

Once the bandwidth has been calibrated, \eqref{eq_th3_cal} specifies the number of tapers $K$ in terms of the target spherical degree and the so-called \emph{Shannon number}
\begin{align*}
\frac{(L+1)^2|\Omega|}{4\pi}.
\end{align*}
As recognized in \cite{sidawi06}, the Shannon number approximately counts the number of significant solutions to the spatio-spectral optimization problem \eqref{eq_intro_sp_problem}, in analogy to the time-bandwidth product in the Landau--Pollak--Slepian theory of time-frequency concentration in  Euclidean space \cite{lan61, lapo62,slepo61, sle78, MR2883827}, \cite[``A Historical View"]{grunbaum2022serendipity}. Though this insight may suggest taking $K \approx {(L+1)^2|\Omega|}/{4\pi}$ tapers in \eqref{eq_intro_sp_problem}, practitioners have long noted that in many applications a specific choice 
\begin{align}\label{eq_intro_kless}
K < \frac{(L+1)^2|\Omega|}{4\pi}
\end{align}
performs better. For example \cite[Figure~6]{multitaper-sphere2} presents numerical evidence supporting \eqref{eq_intro_kless} and notes
that the inclusion of additional
tapers decreases estimation efficiency for sufficiently
colored spectra (red spectra). Theorem \ref{th_3} supports such choices by ensuring minimax optimality. To some extent, this development parallels the analysis in \cite{MR4449077}, which discusses the ``short version" of Thomson's time-series estimator \cite{tho82}.

Let us note that the symbol $\simeq$ in \eqref{eq_th3_cal} allows for an approximate calibration, where by $\simeq$ we mean the ratio of the quantities is bounded above and below by freely chosen constants that impact the constant implied in \eqref{eq_th3_mse_opt} and $l_0$. See Theorem \ref{th_3_plus} for a more quantitative version of Theorem \ref{th_3}.

We also mention en passant that the implementation of the spherical multi-taper does not require computing each individual eigenfunction of the concentration operator with high accuracy, which can be numerically challenging. Rather, it is the corresponding spectral subspace that matters; any orthonormal basis of this subspace implements the same estimator, which supports the favorable numerical performance of the 
SDW estimator; see, e.g., \cite{anro20}. See also \cite{gruenbaum} for   methods for computing individual eigenfunctions associated with spherical caps accurately.

\subsection{A variant of the SDW method}
\label{sec_variant}
In the SDW method, the bandwidth $L$ determines the range $l-L\le n \le l +L$ over which information about neighbors $S_n$ is used to predict the target $S_l$. 
Theorem \ref{th_3} prescribes the optimal calibration \eqref{eq_th3_cal} of
$L$ in terms of $l$ and the smoothness parameter $\beta$. This has a few practical disadvantages: First, it requires diagonalizing the operator $T_{\Omega,L}$ for each single $l$, $\beta$. Second, the size of $L$ is polynomial in $l$.

The idea behind the following variant is to decouple the parameter $L$ from the number of neighboring coefficients $S_n$ that are used in approximating $S_l$. Consider a separate parameter $r\ge 0$ and define
\begin{align}\label{eq_intro_variant}
 \widehat{S^r_l} =\frac{1}{K(2r+1)}\sum_{k=1}^K\sum_{n=l-r}^{l+r}\frac{4\pi}{2n+1}\sum_{m=-n}^n \left|\int_{\S^2}X(w)h_k(w)Y_n^m(w)d\sigma(w)\right|^2 ,
\end{align}
where $h_k$ are the eigenfunctions of $T_{\Omega,L}$. The choice $r=0$ recovers the standard SDW method, whereas, for $r\ge1$, the variant leverages information on $S_n$ with $|n-l|\le r+L$.

The main insight is that one can choose large $r$ to leverage as much useful information as regularity allows, while keeping $L$ small, which translates to reduced computational costs of the eigendecomposition. In fact, our method of proof can be adapted to show that
$\widehat{S^r_l}$ can achieve optimal minimax rates with a choice $L\simeq \log^5(l)$, though we do not pursue this here to avoid additional technicalities.

\subsection{Spectral deviation of the concentration operator}

As a key step in our analysis, we address a problem at the interface of harmonic analysis and spectral theory, which is of independent interest, namely the precise quantification of the spectral profile of the concentration operator $T_{\Omega,L}$.

By restricting a function to a domain on the sphere and then projecting the result onto a subspace of spherical harmonics, the operator $T_{\Omega,L}$ provides an approximate form of simultaneous spatial and frequency projection, much in analogy to the classical theory of time and frequency restriction for the Euclidean space \cite{MR2883827}. We study the extent to which this operation resembles a true projection by proving the following estimate on the number of eigenvalues of 
$T_{\Omega,L}$ that are simultaneously away from $0$ and $1$.
\begin{theorem}\label{thm:concentration-intro}
    Let $\Omega\subseteq\S^2$ be admissible with parameters $C_\Omega,\alpha_\Omega$ (see the definitions of  Section~\ref{sec_omega}). Let $ L\in\N$ and $0<\varepsilon<\tfrac{1}{2}$. Then,
    \begin{align}\label{eq:thm-conc-intro}
        \#\big(\sigma(T_{\Omega,L})\cap (\varepsilon,1-\varepsilon)\big)
  \lesssim 
\frac{L|\partial\Omega|}{\alpha_\Omega}\, \log^3\left(\frac{
LC_\Omega |\partial \Omega| }{\alpha_\Omega\varepsilon  }\right).
    \end{align}
(Here, eigenvalues are counted with multiplicity.)
\end{theorem}
The spectral estimate \eqref{eq:thm-conc-intro} shows how close finite expansions of spherical harmonics can get to idealized concentration on $\Omega$. Its main features are
(a) it is explicit in the spherical degree $L$, the concentration domain $\Omega$ and the spectral threshold $\varepsilon$; (b) it depends very moderately on $\varepsilon$ (as a poly-logarithmic factor); (c) it applies to domains with very general geometry.

As a consequence of Theorem \ref{thm:concentration-intro}, we see that the spectrum of the spherical concentration operator behaves similarly to the one of analogous operators that truncate the usual Fourier transform on the Euclidean space \cite{lan61, lapo62,slepo61, sle78, MR2883827}. In particular, the eigenvalues cluster closely to $1$ or $0$, separated by a sharp transition region, called the \emph{plunge region} \cite[Chapter 4]{tenlec}, which is centered around the Shannon number $\text{tr}(T_{\Omega,L})=\tfrac{|\Omega|(L+1)^2}{4\pi}$. 

Unlike for Fourier concentration operators where there has been a recent wave of results \cite{HuIsMa,israel15,IsMa,KaRoDa,MaRoSp}, there are only few analytic results on the sphere. 
Numerical observations of the plunge region   suggest growth of order $O(L)$   \cite{dasi08,sidawi06}. 
Notably, \cite[Theorem 2.3]{levi-marzo-oc} establishes the asymptotics of the difference of moments $\text{tr}(T_{\Omega,L}-T^2_{\Omega,L})\asymp |\partial \Omega|L\log L$ as $L\to \infty$; see also \cite{beltran-marzo-oc,marzo}. Their result can be used to obtain plunge region bounds such as \eqref{eq:thm-conc-intro}, however with a much worse dependence on the spectral margin $\varepsilon$ (of order $1/\varepsilon$ instead of $\log^3(1/\varepsilon)$), which is insufficient for our purposes. The extra precision of Theorem \ref{thm:concentration-intro} on the spectral threshold is essential to capture the minimax rates associated with each spherical covariance class.

\subsection{Summary of conclusions}
A first conclusion from Theorems \ref{th_1} and \ref{th_2} is that, for moderately colored spectral densities, accurate one-shot spectral estimation with limited spherical observations is possible for high-degree spectral components but may be inaccurate for lower harmonics. This agrees with the practitioners' expectation that lower harmonics mostly correspond to a smooth background, while \emph{high spectral harmonics reveal salient features that should be more easily identifiable}.

Second, Theorems \ref{th_1} and \ref{th_2} identify a \emph{regime change} depending on the spectral smoothness parameter $\beta$. For high smoothness, $\beta>1/2$, the minimax rates are independent of the geometry of the acquisition domain. Notwithstanding, the volume and perimeter of the domain do impact the performance of particular estimators such as the multi-taper, as we show in Theorem \ref{th_3_plus}, which is a more precise version of Theorem \ref{th_3}. For lower smoothness, $\beta \leq 1/2$, we find that
minimax rates are driven not only by volume and perimeter, but also by the subtler property of \emph{distance deficiency}. 

Third, Theorem \ref{th_3} contributes to the discussion on the calibration of the spherical multi-taper, showing that the practice of using \emph{short versions}, that is, choosing a number of tapers $K$ below the Shannon number, is well justified, as it is minimax-optimal for a corresponding spectral smoothness. Based on this insight, we find that other variants of the multi-taper, 
such as \eqref{eq_intro_variant}, share the same optimality while offering practical advantages.

\subsection{Technical overview and related literature}

Our work is related to the literature on high-frequency
asymptotics for spherical random fields \cite{marinucci2010, durastanti2014}. While these works focus on observations taken on the full sphere, other contributions such as \cite{baldi2009} develop estimators for restricted observation domains based on needlet wavepackets. Closer to our work is the theory of spherical multi-tapering 
\cite{wie-sim,sidawi06,multitaper-sphere2,dasi08}, which we complement with minimax
analysis.

The lower bounds in Theorem \ref{th_1} and in the first case of Theorem \ref{th_2} are not particular to restricted acquisition geometries and also
hold  for measurements taken on the whole sphere. We prove them with a standard two-point Le Cam argument; see, e.g., \cite[Chapter~2]{tsy09}.

The rest of the results require taking into account the acquisition geometry.
For the third case in Theorem \ref{th_2}, the challenge lies in obtaining precise geometry-dependent bias estimates. Building upon the Euclidean setting \cite{MR2676885,carezh13}, we construct two different processes that are indistinguishable from measurements on a distance deficient set $\Omega$. We do this by truncating the covariance function of a process to the set of angles achievable within $\Omega$. Once the bias has been precisely quantified, the variance can be estimated by Gaussianity, using the orthogonality of the tapers, as in \cite{LiRo}.

The core technical work is in the proof of Theorem~\ref{thm:concentration-intro}. Here, we resort to a set of techniques from harmonic analysis, signal processing and spectral theory. Importantly, we draw on the work of
Karnik, Romberg and Davenport \cite{KaRoDa} on the restriction of the Fourier transform to a one-dimensional interval, and its discrete analog for Fourier series. Indeed, Karnik, Romberg and Davenport established quasi-optimal non-asymptotic bounds on the eigenvalue distribution of the so-called discrete prolate matrix $B$ via a \emph{low-rank displacement argument}. Their approach controls the number of eigenvalues of $B$ in the transition (plunge) region via the singular value decay of a matrix $X$ satisfying $X^\ast X=B-B^2+E$, where $E$ has small norm. Due to the Christoffel--Darboux structure of the integral kernel of $X$, one can construct matrices $C$ and $D$ with separated  spectra such that $CX-XD$ has low rank. Exploiting this low-rank displacement structure, they establish exponential singular value decay by combining 
a result of Beckermann and Townsend \cite{BeTo} with estimates for Zolotarev numbers \cite{RTW}. This strategy is in principle applicable to all Christoffel--Darboux kernels,  which appear in random matrix theory and the theory of orthogonal polynomials. See also \cite{www} for a related strategy applied to similar algebraic structures.

We find and implement a similar low-rank displacement method for the sphere that is precise enough to handle irregular acquisition geometries. We shall investigate the \emph{squared Hankel operator} $T_{\Omega,L}-T_{\Omega,L}^2 =(\chi_{\Omega^c}\Pi_L\chi_\Omega)^\ast \chi_{\Omega^c}\Pi_L\chi_\Omega$, where $\Pi_L$ denotes the projection onto the span of the spherical harmonics up to degree $L$, and exploit the fact that the kernel of $\Pi_L$ can be written in terms of Christoffel--Darboux kernels for the associated Legendre polynomials (see Lemma \ref{lemcd}). 
To implement this approach for a domain with intricate geometry, we develop a domain decomposition argument. This step introduces significant technical challenges. Indeed, while, in the setting of \cite{KaRoDa}, $C$ and $D$ can be chosen as linear multiplication operators, the non-Euclidean geometry of the sphere and the generality of our admissible concentration domains require the use of \emph{polynomial multiplication operators}, whose degrees impact the displacement rank and therefore require very careful control.

As for related results in spectral theory, for spherical caps, Grünbaum, Longhi and Perlstadt \cite{gruenbaum} established the existence of a second-order differential operator commuting with the concentration operator. This yields a potential alternative approach to the eigenvalue estimation problem, albeit only valid for spherical caps. Second, we mention the intense recent work on non-asymptotic spectral estimates for Fourier concentration operators in the Euclidean space \cite{HuIsMa,israel15,IsMa,KaRoDa,kul2,kulikov-larsen,MaRoSp}. In particular, \cite{HuIsMa,MaRoSp} use domain decomposition techniques.

\section*{Declaration on the (non)-use of generative AI}
This article was written entirely without using AI. We did use AI tools to proofread the article, which led to the correction of a number of small inaccuracies and typos and some additional citations; see Appendix \ref{sec_ai_more} for details.
 
\section{Preliminaries}
\label{sec_prel}

\subsection{Notation} Throughout this paper we will follow the convention that we use $w,w',x,y$  for variables in $\S^2$,  and $t,s$ for variables in $[-1,1]$.  
We denote the canonical unit vectors by $e_i\in\R^3$ and the inner product of $x$ and $y$ by $x\cdot y$. For a set $\Omega\subset\S^2$, its complement is given by   $\Omega^c:=\S^2\smallsetminus \Omega$. The spherical cap with center $x$ and polar angle $\alpha$ is defined by $C_\alpha(x)=\{y\in\S^2:\ \langle x,y\rangle \geq \cos(\alpha)\}$. In what follows, we write $a\lesssim b$ if there exists a constant $C$ that may only depend on the parameter $\beta$ such that $a\le Cb$, while in the introduction dependencies are specified explicitly. Moreover, for a compact operator $T$ we denote its singular values in decreasing order (with multiplicity) by $\sigma_k(T)$. Similarly, for $T$ positive and compact, we write $\lambda_k(T)$ for its eigenvalues in decreasing order. When there is no room for confusion we simply write $\lambda_k$. We will also denote the spectrum of an operator $T$ by $\sigma(T)$. By a slight abuse of notation, we understand expressions like $\#(\sigma(T)\cap (a,b))$ as the number of eigenvalues between $a$ and $b$ counted with multiplicity.

\subsection{Minimax lower bounds}  Let $X_0,X_1$ be two  random variables,  $\theta  $ be a function acting on the random variables  and assume that $\widehat{\theta }$ is any estimator of $\theta(X)$ based on a single observation.  A two-point Le Cam argument (see, e.g., \cite[Theorem 5.3]{Mao} or \cite[Theorem 2.2.(i)]{tsy09}) then shows that 
$$
\inf_{\widehat{\theta}}\sup_{X\in\{X_0,X_1\}}\E_{X}\big[(\widehat{\theta}-\theta(X))^2\big]\ge \frac{(\theta(X_0)-\theta(X_1))^2}{4}\big(1-\text{TV}(X_0,X_1)\big).
$$
where $\text{TV}$ is the total variation distance. 
Let $\text{KL}(X_0\, ||\, X_1)$ denote the Kullback--Leibler divergence. Then 
\begin{align*}\text{TV}(X_0,X_1)&\leq \sqrt{\frac{1}{2}\text{KL}(X_0\, ||\, X_1)}.
\end{align*}
Moreover, the Kullback-Leibler divergence of two multivariate normal distributions $\mathcal{N}(0,\Sigma_0)$ and $\mathcal{N}(0,\Sigma_1)$, $\Sigma_i\in\R^{N\times N}$, is given by
\begin{equation*}
    \text{KL}\big(\mathcal{N}(0,\Sigma_0)\, ||\, \mathcal{N}(0,\Sigma_1)\big)=\frac{1}{2}\left(\text{tr}(\Sigma^{-1}_1\Sigma_0)-N+\log\left( \frac{\det \Sigma_1}{\det \Sigma_0}\right)\right).
\end{equation*}

\subsection{Basic properties of spherical harmonics and Legendre polynomials}

Let $\theta\in
[0,\pi]$ and $ \varphi\in[0,2\pi),$ and denote by 
 $Y_l^m$  the \emph{real} spherical harmonics
$$
Y_l^m(\theta,\varphi)= \begin{cases}
(-1)^m\sqrt{2}   \sqrt{\frac{(2l+1)}{4\pi}
\frac{(l-|m|)!}{(l+|m|)!}}\,P_l^{|m|}(\cos\theta)\,\sin(|m|\varphi), &  m<0,\\
  \sqrt{\frac{(2l+1)}{4\pi}}
 \,P_l(\cos\theta) ,  & m=0,
\\
(-1)^m\sqrt{2}  \sqrt{\frac{(2l+1)}{4\pi}
\frac{(l-m)!}{(l+m)!}}\,P_l^m(\cos\theta)\,\cos(m\varphi), & m>0 ,
\end{cases}  
$$
where  $0\leq |m|\leq l$, $l\in \N_0$, and $P_l^m$ denotes the
associated Legendre function of degree $l$ and order $m$
\cite[14.7.10]{NIST10}
\begin{equation*}
P^m_l(t)=\frac{(-1)^{m+l}}{2^l l!}( 1-t^2 )^{m/2}
\frac{d^{m+l}}{dt^{m+l}}( 1-t^2)^l,\qquad t\in[-1,1].
\end{equation*}
Here $P_l=P_l^0$ is the Legendre polynomial of degree $l$, normalized so that
\begin{equation}\label{orth-leg}
\int_{-1}^1P_l(t)P_n(t)dt=\delta_{l,n}\, \frac{2}{2l+1}.
\end{equation}
The spherical harmonics form an orthonormal basis of $L^2(\S^2)$ and the \emph{spherical harmonic coefficients} for $f\in L^2(\S^2)$ are given by
$$
\widehat{f}(l,m)=\langle f,Y_l^m\rangle =\int_{\S^2}f(w)Y_l^m(w)d\sigma(w).
$$
The spherical harmonics satisfy the well-known addition theorem \cite[14.30.9]{NIST10}
\begin{equation}\label{eq:addition-theorem}
    \sum_{m=-l}^lY_l^m(w) Y_l^m(w')=\frac{2l+1}{4\pi}P_l(w\cdot w').
\end{equation}

We also recall the Christoffel-Darboux formula for the associated Legendre functions (e.g., \cite[Theorem 3.2.2]{sze91}) 
\begin{equation}\label{christoffel-darboux}
\sum_{\ell=m}^{n} (2\ell+1)\,
\frac{(\ell-m)!}{(\ell+m)!}\,
P_\ell^m(t)\,P_\ell^m(s)
=
\frac{n-m+1}{t-s}\,
\frac{(n-m)!}{(n+m)!}
\Big[
P_{n+1}^m(t)P_n^m(s)
-
P_n^m(t)P_{n+1}^m(s)
\Big].
\end{equation}
Let us list several properties of the Legendre polynomials that we will use throughout. Recall the Sturm--Liouville equation,
\begin{align}\label{eq:sturm}
    \left((1-t^2)P_l'\right)'(t)=-l(l+1)P_l(t).
\end{align}
From \cite[p.173 (7)]{bye} we deduce
\begin{equation}\label{eq:int-legendre}
\int_s^1 P_l(t)dt
=\frac{P_{l-1}(s)-P_{l+1}(s)}{2l+1},\quad l\in\N.
\end{equation}
The Legendre polynomials satisfy (see, e.g., \cite[Section 13.1]{MR2840154})
\begin{align}
\label{eq:specialvalues}
    P_l(-t)&=(-1)^lP_l(t), \qquad P_l(1)=1, 
    \qquad
    P_{l+1}'(0)=(l+1)P_{l}(0), 
    \end{align}
    and
    \begin{align*}P_l(0)&=\begin{cases}
        (-1)^{k}4^{-k}\binom{2k}{k} & \text{if } l=2k
        \\ 0 & \text{otherwise }
    \end{cases},\qquad l\ge 0. \notag
\end{align*}
Also, by \cite[Theorem~7.33.3]{sze91},
\begin{equation}\label{eq_boundlegdif}
|P_{l-1}(t)-P_{l+1}(t)|\lesssim (1-t^2)^{1/4}l^{-1/2}, \qquad -1\le t\le 1,\ l\ge 1.
\end{equation}
For $n\le l$, the product of two Legendre polynomials can be written as \cite[8.915 (5)]{grary07}
\begin{align}
\label{eq_prod}
     P_l(t)P_n(t)=\sum_{j=0}^{n} a_{n,l,j}(2(l+n-2j)+1) P_{l+n-2j}(t),
\end{align}
where
\begin{align*}
    a_{n,l,j}=\frac{\binom{2j}{j}\binom{2l-2j}{l-j}\binom{2n-2j}{n-j}}{\binom{2l+2n-2j}{l+n-j}(2(l+n-j)+1)}=\begin{pmatrix} l & n &  l+n-2j
    \\ 0 & 0 & 0 
    \end{pmatrix}^2,
\end{align*}
and the right-hand side is the square of a Wigner 3j-symbol \cite[Chapter 34]{NIST10}.

We will use the following consequences. 
First, using the estimate
\begin{align}
    \label{eq_binom}
    \frac{4^k}{\sqrt{\pi(k+\tfrac{1}{3})}}\le \binom{2k}{k}\le \frac{4^k}{\sqrt{\pi(k+\tfrac{1}{4})}}, \qquad k\ge 0,
\end{align}
we get
\begin{align}
\label{eq_prodcoeff}
    a_{n,l,j}&\le\big((j+\tfrac{1}{4})(l-j+\tfrac{1}{4})(n -j+\tfrac{1}{4})(2(l+n-j)+1)\big)^{-1/2}. 
    \end{align}
Second, by orthogonality,
\begin{equation}
\label{eq:wigner-legendre}
 \int_{-1}^1 P_l(t)P_n(t)P_r(t)dt=2\begin{pmatrix}
 l & n& r\\ 0&0&0
 \end{pmatrix}^2,
\end{equation}
where we note that the expression on the right-hand side vanishes if $r\neq l+n-2j$ with $j$ as in \eqref{eq_prod}. 
In particular, this implies that
\begin{align}\label{coeff-PP}
    \widehat{P_lP_n}(r,0)=\sqrt{4\pi(2r+1)}\begin{pmatrix}
 l & n& r\\ 0&0&0
 \end{pmatrix}^2.
\end{align}
Third, evaluating \eqref{eq_prod} at $t=1$,
\begin{equation}\label{eq:wigner-identity}
\sum_{n=0}^\infty(2n+1)\begin{pmatrix}
 l & n& r\\ 0&0&0
 \end{pmatrix}^2=1.
\end{equation}

\subsection{Convolution on \texorpdfstring{$\S^2$}{the sphere}}

We recall spherical convolution with a zonal filter and its convolution theorem, see, for example,  \cite{freeden1996, narco-uncertainty,
  kennedy2011}. 
Let $g$ be a {\em zonal filter}, i.e., a function on $\S^2 \subset
\R^3$ that only depends on the $z$-coordinate. A zonal filter can be
viewed as a function defined on the interval $[-1,1]$ in the sense of $g(w)=g^\flat( w\cdot e_3 )$,
with $g^\flat:[-1,1]\to\C$. The convolution with the zonal function $g$ is defined as follows
\begin{equation} \label{def-convo}
(f\ast g)(w):=\int_{\S^2}f(w')g^\flat\big( w\cdot w' \big)d\sigma(w'), 
\qquad\qquad w\in\S^2.
\end{equation}

\noindent Then the following convolution theorem holds, see, for example, \cite{driscoll}.
\begin{lemma}\label{lemma-convolution}
If   $f\in L^2(\S^2)$ and $g\in
L^2(\S^2)$  is a zonal filter, then
\begin{equation} \label{conv-thm}
\widehat{f\ast g}(n,m) =
\sqrt{\frac{4\pi}{2n+1}}\, \widehat{f}(n,m)\, \widehat{g}(n,0)
\end{equation}
for $|m| \le n$ and $n \in\N_0$.
\end{lemma}

\subsection{Concentration operators}

For $\Omega\subset \S^2$ with nonzero surface measure and $L\in \N$, we define
$$
T_{\Omega,L}=\chi_\Omega  \Pi_{L} \chi_\Omega,
$$
where
$$
\Pi_{L}f(w)=\sum_{l=0}^L\sum_{m=-l}^l\widehat{f}(l,m)Y_l^m(w)
$$
is the projection onto the spherical harmonics of degree $\le L$.
Let $\{h_k\}_{1\le k\le(L+1)^2}$ be a family of orthonormal (real-valued) eigenfunctions corresponding to the nonzero eigenvalues $\lambda_k=\lambda_k(T_{\Omega,L})$. The family  $\{\widehat{h}_k\}_{1\le k\le(L+1)^2}$ is also orthogonal over the set of indices with $l\le L$:
\begin{equation}\label{eq:double-orth}
  \sum_{l=0}^L\sum_{m=-l}^l\widehat{h}_k(l,m)\widehat{h}_s(l,m)=\lambda_k\delta_{k,s}.  
\end{equation}

\subsection{Admissible sets}
\label{sec_omega}

\begin{figure}[htbp]
\centering
\includegraphics[width=0.4\linewidth]{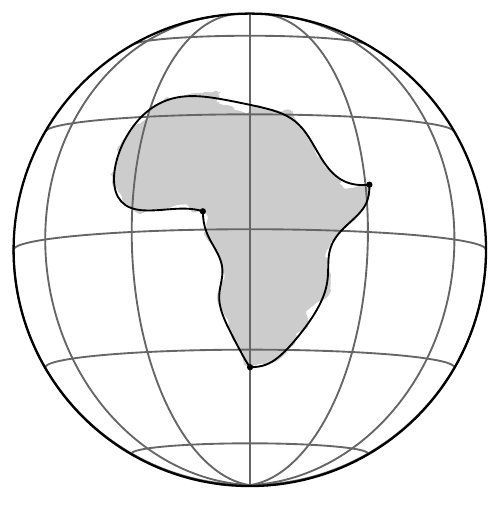} \hspace{0.05\linewidth}
\includegraphics[width=0.4\linewidth]{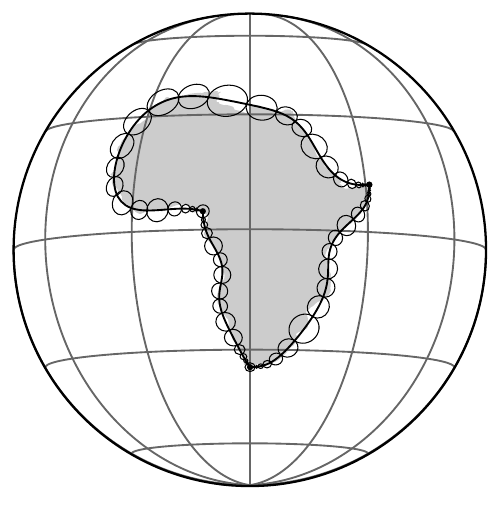}  
\caption{Left: approximation of the outline of mainland Africa from Natural Earth~\cite{NaturalEarth} (grey) with 3 polynomial curves with controlled derivatives. Right: the caps $\{C_{\eta_i/4}(x^{(i)})\}_{i\in I}$ cover the boundary with $\tfrac{C_\Omega|\partial\Omega|}{\alpha_\Omega}\le 30$.}
  \label{fig:africa}
\end{figure}

We work with sets $\Omega\subset\S^2$ with a piecewise analytic boundary (see Definition \ref{defad}). In our results (cf. Theorem \ref{th_3_plus}), the dependence on the geometry of $\Omega$ takes the form
\[C(\Omega)\simeq \frac{C_\Omega|\partial\Omega|}{\alpha_\Omega},\]
where $|\partial\Omega|$ is the 1-dimensional Hausdorff measure of the boundary and $\alpha_\Omega$ measures the average resolution at which there is a uniform bound $C_\Omega$ on the derivatives of the smooth parts of the boundary. We point out that this magnitude controls up to a constant the number of singularities (see \eqref{eq:boundI}). In practice, our results are meaningful provided the boundary is piecewise analytic with  quantitative control over the length and regularity of the smooth parts as well as on the number of singularities. For applications in geosciences, for example, our results apply to approximations of an arbitrary geographically relevant region up to a fixed resolution (see Figure~\ref{fig:africa}). Although the strong regularity assumption we impose does not seem to be a real obstruction, the curvature does seem to play a role. We suspect the correct geometric dependence may involve a quantity like the total absolute curvature of $\partial\Omega$ (cf. \cite{RTW}). 

\begin{definition}
    \label{defad}
     We say a compact domain $\Omega\subset\S^2$ has a \emph{piecewise analytic boundary} if for every $x\in \partial \Omega$ there exist $\eta\in(0,\pi/2)$, a continuous function $g:(-\eta,\eta)\to\R$ and an orthonormal basis $\mathcal{B}$ of $\langle x\rangle^\perp$ such that
          \begin{enumerate}[label=(\alph*)]
        \item\label{ita} Both ${g|}_{(-\eta,0]}$ and ${g|}_{[0,\eta)}$ can be extended analytically to $(-\eta,\eta)$;
        \item\label{itb} Let $\pi_{x}:\R^3\to \R^2$ be the projection onto $\langle x\rangle^\perp$, expressed in the basis $\mathcal{B}$. Then
        \begin{align*}
        \pi_{x}(\Omega\cap  C_{\eta} (x)) &=\{u \in  B_{\sin(\eta)}(0):\  u_2\le g(u_1)\}.
    \end{align*}
    \end{enumerate}

\end{definition}

 By a compactness argument and the Vitali covering lemma, for a domain $\Omega$ with piecewise analytic boundary, there is a constant $C_\Omega\ge 1$ satisfying the following properties: There exist a finite collection $\{x^{(i)}\}_{i\in I}\subseteq \partial  \Omega$ and   functions $g_{i}:(-\eta_{i},\eta_{i})\to\R$ as before which additionally satisfy: 
     \begin{enumerate}[label=(\roman*)]
 \item $  \eta_{i}\le 1 $;
         \item $ \partial  \Omega \subseteq \bigcup_{i\in I} C_{\tfrac{\eta_{i}}{4}}(x^{(i)});$
         \item $ \big\{C_{\tfrac{\eta_{i}}{12}}(x^{(i)})\big\}_{i\in I}$ are pairwise disjoint;
         \item\label{itiv} One has
         \[g_i(x)=\begin{cases}
             \sum_{k\in\N}a_{k,i}^{-} x^k & -\eta_i< x\le 0
             \\ \sum_{k\in\N}a_{k,i}^{+} x^k & 0\le x<\eta_i
         \end{cases},\]
         and $\sup\{(|a_{k,i}^{-}|+|a_{k,i}^{+}|)\eta_i^k\}_{k,i}\le C_\Omega$.
     \end{enumerate}
     We also denote the average interval length by 
\[\alpha_\Omega  = \frac{1}{\#I}\sum_{i\in I}\eta_{i}.\]
We say such an $\Omega$ is \emph{admissible with parameters $C_\Omega$ and $\alpha_\Omega$}. Notice that the average interval length times the cardinality of the covering can be controlled in terms of $|\partial\Omega|$. Indeed, for every $i\in I$ the graph of $g_i$ joins $0\in\R^2$ with two points in $\partial B_{\sin(\eta_i/12)}(0)$ and so
\begin{align*}
|\partial\Omega|\ge \sum_{i\in I} |\partial \Omega \cap C_{\eta_i/12}(x^{(i)})|\ge \sum_{i\in I} |\pi_{x^{(i)}}(\partial \Omega \cap C_{\eta_i/12}(x^{(i)}))|\geq \frac{1}{12}  \sum_{i\in I} \eta_i=\frac{\alpha_\Omega \#I}{12},
\end{align*}
where we used $\sin t\geq t/2$  for $0\leq t\leq \pi/2.$ 
Similarly, by Definition~\ref{defad}\ref{itb}, for every $i\in I$
\[|\partial\Omega|\ge |\partial \Omega \cap C_{\eta_i}(x^{(i)})|\ge 2\sin(\eta_i) \ge \eta_i.\]
Averaging over $I$, we arrive at
\[|\partial\Omega|\ge\alpha_\Omega.\]
In particular, 
\begin{align}
\label{eq:boundI}
    \frac{|\partial\Omega|}{\alpha_\Omega}\ge \max\left\{1,\frac{\#I}{12}\right\}.
\end{align}

\subsection{Low-rank displacement and Zolotarev numbers}

For closed sets $E,F\subseteq\C$ and $k\ge0$, the $k$-th Zolotarev number is defined as
\[\zz_k(E,F)=\inf_{r}\frac{\sup_{z\in E}|r(z)|}{\inf_{z\in F}|r(z)|},\]
where the infimum runs over rational functions $r=p/q$ with $\deg(p),\deg(q)\le k$. The following result is an extension of \cite[Theorem 2.1]{BeTo} from matrices to operators.
We omit the proof, since it is identical.

\begin{lemma}\label{lemcirc}
    Let $H_1,H_2$ be Hilbert spaces, $A_1\in B(H_1)$, $A_2\in B(H_2)$ be normal operators with disjoint spectra and $T\in B(H_1,H_2)$ be compact, such that $A_2 T-T A_1$ has rank $1\le \nu<\infty$. Then, for $k\ge 1$,
    \begin{align*}
        \sigma_{\nu k+1}(T)\le \zz_k(\sigma(A_1),\sigma(A_2))\|T\|.
    \end{align*}
\end{lemma}

We will also need the following bound for the Zolotarev numbers of two intervals \cite[Section 3]{BeTo} (see also \cite[Corollary 5]{KaRoDa}).
\begin{lemma}\label{lemzolo}
    For any two disjoint intervals $[c_1, c_2]$ and $[d_1, d_2]$, and any integer $k\ge 0$,
\begin{align*}
    \zz_k([c_1, c_2], [d_1, d_2]) \le 4 \exp\left(-\frac{\pi^2k}{\log(16\gamma)}\right),\qquad \text{where}
\qquad
\gamma = \frac{
(d_1 - c_1)(d_2 - c_2)}{
(d_2 - c_1)(d_1 - c_2)}.
\end{align*}
\end{lemma}

\section{Lower bounds}

In this section we prove the lower bounds in Theorems~\ref{th_1} and \ref{th_2}. The following estimate assumes a complete measurement on the whole sphere and establishes the lower bounds for  Theorem~\ref{th_1} as well as for the first case of Theorem~\ref{th_2}.

 \begin{proposition}\label{proplow}
For  $l\in \N$, $\beta\geq 0$,
\[\inf_{\widehat{S}_l}\sup_{X\in \mathcal{F}_\beta(1)}\E_X\big[(\widehat{S}_{l}-S_l)^2\big]\gtrsim\begin{cases}
    l^{-1} & \text{if } 0\le\beta\le 1/2
    \\ l^{-2(1+\beta)/3} & \text{if } 1/2\le \beta\le 1
    \\ l^{2/3-2\beta} & \text{if } 1\le \beta<\infty
\end{cases},\]
where $\widehat{S}_l$ is any estimator of $S_l$ based on a single realization of $X$ observed on $\S^2$. The implied constants depend only on $\beta$.
\end{proposition}
\begin{proof}
We define two processes $X^{(1)},X^{(2)}$ given by
\[X^{(i)}(w)=\sum_{n=0}^\infty \sqrt{S_n^{(i)}}\sum_{m=-n}^n \xi_{nm}^{(i)}Y_n^m(w),\]
where $S_n^{(i)}\ge 0$, $\xi_{nm}^{(i)}\sim \mathcal{N}(0,1)$ are i.i.d. and $i=1,2$. For isotropic processes we can define $S_{n,X}:=\vv(\widehat{X}(n,m))$ for any/every $m$. With this notation,
\[S_{n,X^{(i)}}=S_n^{(i)}.\]

\textbf{Case $\boldsymbol{ 0\leq \beta\le 1/2}$:}
Let $S_{n}^{(1)}=1$ for every $n\in\N_0$. Define $S_n^{(2)}=1$ for $n\neq l$ and $S_l^{(2)}=1-1/(\sqrt{l+1})$. By construction, $X^{(1)},X^{(2)}\in \mathcal{F}_\beta(1).$ From Section~\ref{sec_prel} we see that
for any estimator $\widehat{S_{l}}(X)$ of $S_{l,X}$,
\begin{align*}
\sup_{X\in\{X^{(1)},X^{(2)}\}}\E_X\big[(\widehat{S_{l}}(X)-S_{l,X})^2\big]
&\ge \frac{(S_l^{(2)}-S_l^{(1)})^2}{4}\left(1-\sqrt{\frac{1}{2}\text{KL}(X^{(2)}\, ||\, X^{(1)})}\right)
\\
&=\frac{1}{4(l+1)}\left(1-\sqrt{\frac{1}{2}\text{KL}\big(\mathcal{N}(0,S_l^{(2)}I_{2l+1})\, ||\, \mathcal{N}(0,I_{2l+1})\big)}\right)
\\
&= \frac{1}{4(l+1)}\left(1-\sqrt{\frac{2l+1}{4} \Big(-\log\Big( 1-\frac{1}{\sqrt{l+1}} \Big) -\frac{1}{\sqrt{l+1}}\Big)}\right)
\\
&\ge c l^{-1}\left(1-\sqrt{\frac{l+1}{2}\Big( \frac{1}{2(l+1)(1-\tfrac{1}{\sqrt{l+1}})}\Big)}\right)\ge c l^{-1},
\end{align*}
where we used that $x+\log(1-x)\ge -\frac{x^2}{2(1-x)}$ in the second to last step.

\textbf{Case $\boldsymbol{1/2\le \beta\le 1}$:}
Again let $S_{n}^{(1)}=1$ for every $n\in\N_0$. For some $1\le r \le l^\beta/2$ to be determined, define   
\[S_n^{(2)}=\begin{cases}
    1-(r-|n-l|)(2l)^{-\beta}, & \text{for } |n-l|\le r-1
    \\ 1 & \text{otherwise}
\end{cases}.\] 
So, $X^{(1)},X^{(2)}\in \mathcal{F}_\beta(1).$ For $m=\sum_{n=l-r}^{l+r}(2n+1)$ and $i=1,2$, define $\Sigma^{(i)}\in \R^{m\times m}$ as the diagonal matrix  $\text{diag}\big(S_{l-r}^{(i)},\ldots, S_{l-r}^{(i)}, S_{l-r+1}^{(i)}, \ldots, S_{l-r+1}^{(i)},\ldots ,S_{l+r}^{(i)}\big)$ where each entry $S_{n}^{(i)}$ is repeated $2n+1$ times. Notice that $\Sigma^{(1)}=I$. Proceeding as before, for any estimator $\widehat{S_{l}}$ of $S_{l,X}$,
\begin{align*}
\sup_{X\in\{X^{(1)},X^{(2)}\}}&\E_X[(\widehat{S_{l}}(X)-S_{l,X})^2]
\ge \frac{\left(S_{l}^{(2)}-S_{l}^{(1)}\right)^2}{4}\left(1- \sqrt{\frac{1}{2}\text{KL}\big(\mathcal{N}(0,\Sigma^{(2)})\, ||\, \mathcal{N}(0,\Sigma^{(1)})\big)}\right)   
\\ &= \frac{r^2(2l)^{-2\beta}}{4}\left(1- \sqrt{\frac{1}{4}\sum_{n=l-r}^{l+r} (2n+1) \Big(-\tfrac{(r-|n-l|)}{(2l)^{\beta}}-\log\big(1-\tfrac{(r-|n-l|)}{(2l)^{\beta}}\big) \Big)}\right)
\\ &\ge \frac{r^2(2l)^{-2\beta}}{4}\left(1- C \sqrt{l \sum_{n=l-r}^{l+r}  (r-|n-l|)^2{l}^{-2\beta}}\right)
\ge \frac{r^2(2l)^{-2\beta}}{4}\left(1- C l^{1/2-\beta} r^{3/2}\right),
\end{align*}
where we applied a Taylor expansion argument as before.
For the previous lower bound to be meaningful we choose $r=\left\lfloor (2C)^{-2/3}l^{2 \beta/3-1/3}\right\rfloor$ which is greater or equal $1$ for $l$ sufficiently large.
In other words, we get
\begin{align*}
\sup_{X\in\{X^{(1)},X^{(2)}\}}\E_X\big[(\widehat{S_{l}}(X)-S_{l,X})^2\big] 
\ge c l^{-2(1+\beta)/3 }.
\end{align*}

\textbf{Case $\boldsymbol{1< \beta<\infty}$:}
Let $c_\beta =\min\{1,(2(\beta-1))^{-1}\}$. Define $S_n^{(1)}=c_\beta (n+1)^{1-\beta}$ for every $n\ge 0$. For some $1\le r \le l/2$ to be determined, define
\[S_n^{(2)}= 
\begin{cases}
        c_\beta (2n -l+r+1)^{1-\beta} & \text{if } l-r\le n \le l
    \\  c_\beta (l+r+1)^{1-\beta} & \text{if } l\le n \le l+r
    \\  S_n^{(1)} & \text{otherwise}
\end{cases}.
\]
Given the choice of $c_\beta$, a straightforward computation shows that $X^{(1)},X^{(2)} \in \mathcal{F}_\beta(1)$. Note that if $r\ll l$
\begin{equation}\label{eq:diff-S_l-case3}
\big(S_n^{(1)}-S_n^{(2)}\big)^2\leq \big(S_l^{(1)}-S_l^{(2)}\big)^2= c_\beta^2 (l+1)^{-2\beta}\big(l+1-(l+r+1)(1+r/(l+1))^{-\beta}\big)^2\asymp l^{-2\beta}r^2.
\end{equation}
As before, 
\begin{align*}
\sup_{X\in\{X^{(1)},X^{(2)}\}}&\E_X\big[(\widehat{S_{l}}(X)-S_{l,X})^2\big]
\ge \frac{\left(S_{l}^{(2)}-S_{l}^{(1)}\right)^2}{4}\left(1- \sqrt{\frac{1}{2}\text{KL}\big(\mathcal{N}(0,\Sigma^{(2)})\, ||\, \mathcal{N}(0,\Sigma^{(1)})\big)}\right) 
\\ & \gtrsim   { r^2l^{-2\beta}} \left(1- \sqrt{\frac{1}{4}\sum_{n=l-r}^{l+r} (2n+1) \left(\tfrac{S_n^{(2)}}{S_n^{(1)}}-1-\log(\tfrac{S_n^{(2)}}{S_n^{(1)}})\right)}\right)  
\\ &=  {r^2l^{-2\beta}} \left(1- \sqrt{\frac{1}{4}\sum_{n=l-r}^{l+r} (2n+1)\left( \tfrac{1}{2}\left(\tfrac{S_n^{(2)}}{S_n^{(1)}}-1\right)^2 +o\left(\left(\tfrac{S_n^{(2)}}{S_n^{(1)}}-1\right)^2\right)\right) }\right)
\\
& \ge {r^2l^{-2\beta}} \left(1-C \sqrt{ \sum_{n=l-r}^{l+r} \frac{2n+1}{(n+1)^{2-2\beta}}  \left( S_n^{(2)}-S_n^{(1)}\right)^2   }\right)
\\
& \ge {r^2l^{-2\beta}} \left(1-Cl^{\beta-1/2} \sqrt{ (2r+1)\left( S_l^{(2)}-S_l^{(1)}\right)^2   }\right)
\\ &\ge   r^2l^{-2\beta}\left(1- C l^{-1/2} r^{3/2}\right),
\end{align*}
where we used \eqref{eq:diff-S_l-case3} to derive the first and the last inequalities.
Choosing $r=\left\lfloor (2C)^{-2/3}l^{1/3}\right\rfloor$ then yields
\begin{gather*}
\sup_{X\in\{X^{(1)},X^{(2)}\}}\E_X\big[(\widehat{S_{l}}(X)-S_{l,X})^2\big]
\ge  c l^{2/3-2\beta}.\qedhere
\end{gather*}
\end{proof} 

Next we show a stronger lower bound for distance deficient sets in the $0\le \beta \le 1/2$ regime. This settles the third case of Theorem~\ref{th_2}.

 \begin{proposition}
\label{proplow2}
Let $\Omega\subset \S^2$ be such that 
$
\{d(w,w'): \ w,w'\in\Omega\}\subseteq [0,\theta_0]$ with $0<\theta_0<\pi$, $0\leq \beta\leq  1/2$.
There exists an absolute constant $C\ge 1$ such that for $l\ge C(\pi-\theta_0)^{-3/2}$,
\begin{align*}
\inf_{\widehat{S}_l}\sup_{X\in \mathcal{F}_\beta(1)} \E_{\chi_\Omega X}\big[(\widehat{S}_{l}(\chi_\Omega X)-S_{l,X})^2\big]\gtrsim (\pi-\theta_0)^4l^{-2\beta},    
\end{align*}
where $\widehat{S}_l$ is any estimator of $S_l$ based on a single realization of $X$ observed on   $\Omega $.
\end{proposition}

\begin{proof}
Fix $l\in\N$, $0\le\beta\le 1/2$, and let $r\ge 1$ be some constant to be determined later. Consider two independent processes $X^{(0)}$ and $Y$ with spectra given by
\begin{align*}
    S_{n,X^{(0)}}&=
    \begin{cases}
        1 & \text{if } n=0
        \\ l^{-\beta} & \text{if } n=l
        \\ 0 & \text{otherwise}
    \end{cases}, \qquad \text{and}
    \\ S_{n,Y}&=r(n+1)^{-\beta}.
    \end{align*}
We let $X^{(1)}=X^{(0)}+Y$.
Denote $t_0=\cos \theta_0$ and write
\begin{align}\label{eq_sx1}
    x_n&=\int_{t_0}^1 \Big(\frac{P_n(t)}{2}+\frac{2l+1}{2}l^{-\beta} P_l(t)P_n(t)\Big) dt 
    \\ &= \frac{1}{2}\int_{t_0}^1 P_n(t) dt +\frac{2l+1}{2}l^{-\beta}  \int_{t_0}^1  P_l(t)P_n(t) dt,\qquad n\ge 0.  \notag
\end{align}
Notice that replacing $t_0$ by $-1$ in the previous expression recovers $S_{n,X^{(0)}}$. We show that $x_n+S_{n,Y}=S_{n,X^{(2)}}$ for some process $X^{(2)}$ that is indistinguishable from $X^{(1)}$ when truncated to $\Omega$. To check $X^{(2)}$ is well-defined we show that $x_n+S_{n,Y}$ is bounded and non-negative (the latter requires the auxiliary process $Y$).
Regarding the first integral from \eqref{eq_sx1}, by \eqref{eq:int-legendre} and \eqref{eq_boundlegdif},
\begin{align}
\label{eq_norm1}
   \left|\int_{t_0}^1 P_n(t) dt\right|&=\frac{|P_{n-1}(t_0)-P_{n+1}(t_0)|}{2n+1}\lesssim (1-t_0^2)^{1/4}n^{-3/2}, \qquad {n\in \N},
   \end{align}
  {and}
   \begin{align}
   \int_{t_0}^1 P_0(t) dt&=1-t_0.
\end{align}
Write $n\wedge m$, $n\vee m$ for the minimum and maximum between $n$ and $m$ respectively and denote $n_0=\big\lfloor\tfrac{l\wedge n}{2}\big\rfloor$. Let $n\neq l$. Using \eqref{eq_prod}, \eqref{eq_prodcoeff} and \eqref{eq_norm1},
\begin{align} 
   \label{eq_wedges}
     \left|\int_{t_0}^1 \right. & \left.\vphantom{\int_{t_0}^1} P_l(t)P_n(t) dt\right|\le\sum_{j=0}^{l\wedge n} a_{n,l,j}(2(l+ n-2j)+1)\left|\int_{t_0}^1P_{l+ n-2j}(t)dt\right| 
     \\ &\lesssim 
     \begin{multlined}[t]
         (1-t_0^2)^{1/4}(l\wedge n+1)^{-1/2}(l\vee n)^{-3/2} \sum_{j=0}^{ n_0}(j+\tfrac{1}{4})^{-1/2} 
         \\ +(1-t_0^2)^{1/4}(l\wedge n+1)^{-1/2}(l\vee n)^{-1/2}\sum_{j=n_0+1}^{l\wedge n} (l\vee n-j+\tfrac{1}{4})^{-1} (l\wedge n-j+\tfrac{1}{4})^{-1/2}
     \end{multlined} \notag
     \\ &\lesssim \begin{multlined}[t](1-t_0^2)^{1/4}(l\vee n)^{-3/2}
     \\+ (1-t_0^2)^{1/4}(l\wedge n+1)^{-1/2}(l\vee n)^{-1/2}\sum_{j=n_0+1}^{l\wedge n} (l\vee n-j+\tfrac{1}{4})^{-1} (l\wedge n-j+\tfrac{1}{4})^{-1/2}. 
          \end{multlined}\notag
\end{align}
Assume that $2(l\wedge n)\le l\vee n $, or in other words, either $2l\le n$ or $n\le l/2$. Then from \eqref{eq_wedges},
\begin{align}\label{eq_wedges2}
     \left|\int_{t_0}^1  P_l(t)P_n(t) dt\right| &\lesssim (1-t_0^2)^{1/4}\left((l\vee n)^{-3/2}+ (l\wedge n)^{-1/2}(l\vee n)^{-3/2}\sum_{j=n_0+1}^{l\wedge n}  (l\wedge n-j+\tfrac{1}{4})^{-1/2}\right) \notag
    \\ & \lesssim  (1-t_0^2)^{1/4}(l\vee n)^{-3/2}.  
\end{align}
Otherwise, if $2(l\wedge n)\ge l\vee n $, that is $l/2\le n\le 2l$,
\begin{align} 
     \left|\int_{t_0}^1  P_l(t)P_n(t) dt\right| &\lesssim (1-t_0^2)^{1/4}\left((l\vee n)^{-3/2}+ (l\wedge n)^{-1/2}(l\vee n)^{-1/2}\sum_{j=n_0+1}^{l\wedge n}  (l\wedge n-j+\tfrac{1}{4})^{-3/2}\right) \notag
     \\ &\lesssim  (1-t_0^2)^{1/4} l^{-1}.\label{eq_wedges3}  
\end{align}
An almost identical proof works for the case $n=l$, with the caveat that the term $j=n=l$ in the sum in \eqref{eq_wedges} should be analyzed separately. In this case one gets,
\[\int_{t_0}^1  P_l^2(t) dt\lesssim (1-t_0)^{1/4}l^{-1}.\]
Joining this with \eqref{eq_sx1}, \eqref{eq_norm1} and either \eqref{eq_wedges2}  or \eqref{eq_wedges3},
\begin{align*}
    |x_n|&\lesssim  \begin{cases}
        (1-t_0)^{1/4} & \text{if } n=0
        \\ (1-t_0)^{1/4}l^{-\beta} & \text{if } n=l
        \\ (1-t_0^2)^{1/4}l^{-\beta} & \text{if } l/2\le n\le 2l,\ n\neq l
        \\ (1-t_0^2)^{1/4} n^{-1/2} & \text{otherwise} 
    \end{cases}.
\end{align*}
Therefore, $x_n+ S_{n,Y}$ is bounded and we may choose $r\ge 1$ independent of $l$ and $t_0$ such that
\[
x_n+ S_{n,Y}\ge 0.\]
So, there exists a zero mean isotropic Gaussian process $X^{(2)}$ with spectral density $S_{n,X^{(2)}}=x_n+ S_{n,Y}$. Moreover, a straightforward computation shows that there exists an absolute constant $M\ge 1$ such that $X^{(1)},X^{(2)}\in \mathcal{F}_\beta(M)$. Renormalizing if necessary, we assume without loss of generality that $M=1$.

Notice that $\chi_\Omega X^{(1)}$ and $\chi_\Omega X^{(2)}$ are identically distributed since they are Gaussian and for any $f,g\in L^2(\S^2)$,
\begin{align*}
    \E[\chi_\Omega X^{(2)}&(f)\chi_\Omega X^{(2)}(g)]=
    \E[ X^{(2)}(\chi_\Omega f) X^{(2)}(\chi_\Omega g)]
   \\ & =\sum_{n=0}^\infty \frac{2n+1}{4\pi} S_{n,X^{(2)}} \int_\Omega \int_\Omega P_n(w\cdot w') f(w) g(w') d\sigma(w)d\sigma(w')
   \\ & =\sum_{n=0}^\infty \frac{2n+1}{4\pi} x_n \int_\Omega \int_\Omega P_n(w\cdot w') f(w) g(w') d\sigma(w)d\sigma(w')+\E[\chi_\Omega Y(f)\chi_\Omega Y(g)]
   \\ & =\begin{multlined}[t]
       \frac{1}{4\pi} \int_\Omega \int_\Omega \chi_{[t_0,1]}(w\cdot w')(1+(2l+1)l^{-\beta}P_l(w\cdot w')) f(w) g(w') d\sigma(w)d\sigma(w')
       \\+\E[\chi_\Omega Y(f)\chi_\Omega Y(g)]
   \end{multlined}
   \\ & =\frac{1}{4\pi} \int_\Omega \int_\Omega (1+(2l+1)l^{-\beta}P_l(w\cdot w')) f(w) g(w') d\sigma(w)d\sigma(w')
       +\E[\chi_\Omega Y(f)\chi_\Omega Y(g)]
\\ & =\E[\chi_\Omega X^{(0)}(f)\chi_\Omega X^{(0)}(g)] +\E[\chi_\Omega Y(f)\chi_\Omega Y(g)]
    =\E[\chi_\Omega X^{(1)}(f)\chi_\Omega X^{(1)}(g)].
\end{align*}
So, 
\begin{align*}
\inf_{\widehat{S}_l}\sup_{X\in \{X^{(1)},X^{(2)}\}}&\E_{\chi_\Omega X}\big[(\widehat{S}_{l}(\chi_\Omega X)-S_{l,X})^2\big]
\\ &\ge  \inf_{\widehat{S}_l}\sup_{X\in \{X^{(1)},X^{(2)}\}} \Big(\E_{\chi_\Omega X}\big[\widehat{S}_{l}(\chi_\Omega X)\big]-S_{l,X}\Big)^2
\\&\ge \frac{1}{2} \inf_{\widehat{S}_l} \Big( \big(\E_{\chi_\Omega X^{(1)}}\big[\widehat{S}_{l}(\chi_\Omega X^{(1)})\big]-S_{l,X^{(1)}}\big)^2+\big(\E_{\chi_\Omega X^{(2)}}\big[\widehat{S}_{l}(\chi_\Omega X^{(2)})\big]-S_{l,X^{(2)}}\big)^2\Big)
\\&= \frac{1}{2} \inf_{\widehat{S}_l} \Big( \big(\E_{\chi_\Omega X^{(1)}}\big[\widehat{S}_{l}(\chi_\Omega X^{(1)})\big]-S_{l,X^{(1)}}\big)^2+\big(\E_{\chi_\Omega X^{(1)}}\big[\widehat{S}_{l}(\chi_\Omega X^{(1)})\big]-S_{l,X^{(2)}}\big)^2\Big)
\\&\ge \frac{1}{4} \big(S_{l,X^{(1)}}-S_{l,X^{(2)}}\big)^2.
\end{align*}
It suffices to bound $S_{l,X^{(1)}}-S_{l,X^{(2)}}$ from below. Assume that $t_0\le 0$. From \eqref{eq_sx1} and \eqref{eq_norm1}, for an absolute constant $C'\ge 1$,
\begin{align}\label{eq:lowsl}
    S_{l,X^{(1)}}-S_{l,X^{(2)}}&\ge  \frac{2l+1}{2}l^{-\beta}  \int_{-1}^{t_0} P_l(t)^2 dt-\frac{ C'(1-t_0^2)^{1/4}}{l^{3/2}}.
\end{align}
Using \eqref{eq:sturm} and integration by parts,
\begin{align}\label{eq:sonin}
    \int_{-1}^{t_0}P_l(t)^2dt&=\frac{1}{2}\int_{-1}^{t_0}P_l(t)^2dt-\frac{1}{2l(l+1)}\int_{-1}^{t_0}P_l(t)\left((1-t^2)P_l'(t)\right)'dt
    \\ &=\frac{1}{2}\int_{-1}^{t_0}\left(P_l(t)^2+\frac{(1-t^2)P_l'(t)^2}{l(l+1)}\right)dt-\frac{(1-t_0^2)P_l'(t_0)P_l(t_0)}{2l(l+1)}.\notag
\end{align}
Denote the integrand on the right-hand side by $E_l$. It is worth pointing out that $E_l$ is the auxiliary envelope function of $P_l^2$ in Sonin's argument (see, for example, \cite[Theorem 7.3.1]{sze91}).
Notice that by \eqref{eq:sturm},
\[E_l'(t)=\left(P_l(t)^2+\frac{(1-t^2)P_l'(t)^2}{l(l+1)}\right)'=\frac{2t P_l'(t)^2}{l(l+1)}.\]
In particular, the envelope is non-increasing on the interval $[-1,0]$. Using \eqref{eq:specialvalues} and \eqref{eq_binom}, we see that
\[E_l(t)\ge E_l(t_0)\ge E_l(0)= P_l(0)^2+\frac{P_l'(0)^2}{l(l+1)}\ge \frac{1}{\pi(l+1)}, \qquad -1\le t \le t_0.\]
Applying this to \eqref{eq:sonin}, completing the square and using our assumption $l(1+t_0)^{3/4}\ge C\ge 1$,
\begin{align*}
    \int_{-1}^{t_0}P_l(t)^2dt&\ge \left(\frac{1+t_0}{2}- \frac{(1-t_0^2)^{1/2}}{4 l^{1/2}(l+1)^{1/2}}\right)E_l(t_0) \ge \frac{1+t_0}{4\pi (l+1)}.
\end{align*}
Joining this with \eqref{eq:lowsl},
\begin{align*}
    S_{l,X^{(1)}}-S_{l,X^{(2)}}&\ge  \frac{(1+t_0)}{8\pi}l^{-\beta}-\frac{C'(1-t_0^2)^{1/4}}{l^{3/2}}
    \ge \frac{(1+t_0)}{8\pi}l^{-\beta}-C'C^{-1} 2^{1/4}(1+t_0) l^{-1/2}
    \\ &\gtrsim (1+t_0) l^{-\beta}\gtrsim (\pi-\theta_0)^2 l^{-\beta},
\end{align*}
provided $C$ is sufficiently large. The case $t_0\ge 0$ is slightly easier since by a parity argument we can bound
\[\int_{-1}^{t_0}P_l(t)^2dt\ge \int_{-1}^{0}P_l(t)^2dt= \frac{1}{2l+1},\]
and plug this into \eqref{eq:lowsl} as before.
\end{proof}

\section{Upper bounds}
In this section we prove the upper bounds in Theorems \ref{th_1} and \ref{th_2}. The error term in Proposition \ref{prop:MSE-2} is written in terms of the eigenvalues of $T_{\Omega,L}$, whose estimates we postpone to Section \ref{sec_spec}. We start by assuming that any distance is attained within $\Omega$ with positive probability.

For $\Omega\subseteq \S^2$, define 
\[f_\Omega(\cos(\theta))=\int_\Omega \frac{\mathcal{H}^1\left(\Omega\cap\partial C_\theta (w)\right)}{\mathcal{H}^1\left(\partial C_\theta (w)\right)} d\sigma(w).\]
Notice that for $g\in L^1(-1,1)$,
\begin{align}
\label{eq:int-identity-f_Omega}
2\pi\int_{-1}^1 f_\Omega(t)g(t)dt&=2\pi\int_0^\pi f_\Omega(\cos(\theta))g(\cos(\theta))\sin(\theta)d\theta
\\&=\int_0^\pi \int_\Omega  \frac{2\pi\sin(\theta)}{\mathcal{H}^1\left(\partial C_\theta (w)\right)} \mathcal{H}^1\left(\Omega\cap\partial C_\theta (w)\right) d\sigma(w) g(\cos(\theta))d\theta \notag
\\&= \int_\Omega \int_0^\pi \mathcal{H}^1\left(\Omega\cap\partial C_\theta (w)\right) g(\cos(\theta))d\theta d\sigma(w) \notag
\\ &=\int_\Omega \int_\Omega g(w\cdot w')d\sigma(w')d\sigma(w).\notag
\end{align}
In particular, taking $g=P_n$ and using \eqref{eq:addition-theorem},
\[\frac{2n+1}{2}\int_{-1}^1 f_\Omega(t)P_n(t)dt=\int_\Omega \int_\Omega \frac{2n+1}{4\pi}P_n(w\cdot w')d\sigma(w)d\sigma(w')=\sum_{m=-n}^n |\widehat{\chi_\Omega}(n,m)|^2,\qquad n\ge 0.\]
So, the function $f_\Omega$ can be understood as the autocorrelation of $\chi_\Omega$ since
\[f_\Omega=\sum_{n=0}^\infty \left(\sum_{m=-n}^n |\widehat{\chi_\Omega}(n,m)|^2\right) P_n.\]
Properly normalized, $f_\Omega$ can also be regarded as the conditional probability of $w,w'$ belonging to $\Omega$ given the null event $\{w\cdot w'=\cos\theta\}$. Indeed, applying \eqref{eq:int-identity-f_Omega} to $g=\chi_{B_\delta(s)}$ with $s\in(-1,1)$ and $\delta\to 0$,
\begin{align}\label{eq:autoc}
\tfrac{\sigma}{4\pi}\otimes\tfrac{\sigma}{4\pi}\big(w,w'\in\Omega  \big|\ w\cdot w'=s\big)
&= \lim_{\delta \to 0}\frac{\sigma\otimes\sigma(\{ w,w'\in\Omega\times\Omega : \ w\cdot w'\in B_\delta(s)\})}{\sigma\otimes\sigma(\{ w,w'\in\S^2\times\S^2 : \ w\cdot w'\in B_\delta(s)\})} 
\\ &=\lim_{\delta \to 0}\frac{\int_{s-\delta}^{s+\delta} f_\Omega(t)dt}{4\pi \int_{s-\delta}^{s+\delta}dt}=\frac{f_\Omega(s)}{4\pi}. \notag
\end{align}

\begin{definition}
    We say $\Omega$ is $\varepsilon$-\emph{distance thick} for some $\varepsilon>0$ if 
\[\inf_{t\in(-1,1)} f_\Omega(t)\ge \varepsilon.\]
\end{definition}
We will first prove the first bound of Theorem~\ref{th_2}. 
\begin{proposition}\label{propthick}
    Let $\Omega$ be $\varepsilon$-distance thick for some $\varepsilon>0$, and $X$ a Gaussian, zero mean isotropic process with bounded spectral density. For $l\in\N_0$ consider the estimator
\[\widehat{S}_l= 4\pi \sum_{n=0}^\infty a_n\sum_{m=-n}^n \left|\int_\Omega X(w) Y_n^m(w) d\sigma(w)\right|^2,\]
where the coefficients $a_n$ are given by
\[g_{l,\Omega}(t):=\frac{P_l(t)}{f_\Omega(t)}=\sum_{n=0}^\infty (2n+1)a_n P_n(t).\]
Then, $\widehat{S}_l$ is well-defined, unbiased and
\begin{align*}
    \vv\big[\widehat{S}_l\big] \le \frac{8\pi \|S\|_\infty^2}{\varepsilon(2l+1)}.
\end{align*}
\end{proposition}
\begin{proof}
Let us briefly justify that the estimator is well-defined. By Wiener's lemma for absolutely convergent Legendre series (see, for example, \cite[Theorem 4.2]{Szw}), one can show that $(a_n)_n\in\ell^1(\N_0,2n+1)$. Furthermore,  the second moments of $(2n+1)^{-1}\sum_{m}|\int_\Omega X Y_n^md\sigma|^2$ are bounded uniformly in $n$. In particular, the series defining $\widehat{S}_l$ is absolutely convergent in $L^2$ as a random series, and the estimator is unbiased. This justifies the computations below.

Notice that, by \eqref{eq:addition-theorem},   \eqref{eq:int-identity-f_Omega}, and \eqref{eq_intro_C}
\begin{align*}
    \E\big[\widehat{S}_l\big]&= \sum_{n=0}^\infty \frac{2n+1}{4\pi} S_n\int_\Omega \int_\Omega P_n(w\cdot w') g_{l,\Omega}(w\cdot w') d\sigma(w)d\sigma(w')
   \\ & = \sum_{n=0}^\infty \frac{2n+1}{2} S_n\int_{-1}^1 P_n(t)g_{l,\Omega}(t)f_\Omega(t)  dt
    \\ &=\sum_{n=0}^\infty \frac{2n+1}{2} S_n\int_{-1}^1 P_n(t)P_{l}(t) d t= S_l.
\end{align*}
For the variance, Wick's formula gives
\begin{align*}
    \vv\big[\widehat{S}_l\big]
    &=2 \int_\Omega \int_\Omega\int_\Omega \int_\Omega C(d(u,u'))C(d(v,v'))  g_{l,\Omega}(u\cdot v) g_{l,\Omega}(u'\cdot v') d\sigma(u)d\sigma(u')d\sigma(v)d\sigma(v')
    \\&=2 \sum_{n,n'=0}^\infty S_n S_{n'} \sum_{m=-n}^n \sum_{m'=-n'}^{n'}\left(\int_\Omega \int_\Omega
    Y_n^m(u)Y_{n'}^{m'}(v)
    g_{l,\Omega}(u\cdot v) d\sigma(u)d\sigma(v)\right)^2
    \\&\le 2 \|S\|_\infty^2 \sum_{n,m} \sum_{n',m'} \left\langle \int_\Omega
    Y_n^m(u)
    g_{l,\Omega}(u\cdot v) d\sigma(u)\chi_\Omega, Y_{n'}^{m'}\right\rangle^2
    \\&\le 2 \|S\|_\infty^2 \sum_{n,m}  \int_\Omega\left|\int_\Omega
    Y_n^m(u)
    g_{l,\Omega}(u\cdot v) d\sigma(u) \right|^2\hspace{-1pt}d\sigma(v)
    \le 2 \|S\|_\infty^2\hspace{-1pt} \int_\Omega \int_\Omega
    g_{l,\Omega}^2(u\cdot v) d\sigma(u) d\sigma(v)
    \\& = {4\pi} \|S\|_\infty^2 \int_{-1}^1 \frac{P_l(t)^2}{f_\Omega(t)}   dt\le \frac{ {4\pi} \|S\|_\infty^2}{\varepsilon} \int_{-1}^1 P_l(t)^2  dt \le \frac{ {8\pi} \|S\|_\infty^2}{\varepsilon(2l+1)},
\end{align*}
where we applied \eqref{eq:int-identity-f_Omega} to derive the first equality in the last line.
\end{proof}
\begin{remark}
The estimator used in Proposition \ref{propthick}
is a continuous analogue of the
correlation-based spectral estimation method introduced
in \cite{szapudi2001}, see also
\cite[Section~6.2.1]{camphuis2022}.
\end{remark}

Now we focus on general sets and moderately colored spectra.

\begin{proposition}\label{prop:MSE-2}
Let $\Omega\subseteq\S^2$ be a compact domain and $X$ a Gaussian zero mean isotropic process with spectral density in $\mathcal{F}_\beta(M)$ for some $\beta>0$ and $M>0$. Let $L\in \N$ and $l\ge 2L$. Then,
\begin{align}
\label{eq_mse2}
    \emph{MSE}(\si_l)
    &\lesssim 
    M^2\, \left(\frac{\min\{l^{-1},l^{1-2\beta}\} |\Omega|L^3}{K^2  \lambda_K^2}+\frac{L^2}{l^{2\beta}}+ l\Sigma_K^2\right)
    ,
\end{align}
where
$$
\Sigma_K=\frac{1}{K}\sum_{k=1}^K(1-\lambda_k),
$$
where $\lambda_k$ denotes the $k$-th eigenvalues of $T_{\Omega,L}$ (see \eqref{eq_intro_locop}). The implied constant depends only on $\beta$.   
\end{proposition}
\begin{proof}
Notice that for $\beta>1$, we have $\|S\|_\infty\lesssim M$.

\textbf{Step 1.} (Bias estimate) For the bias we get 
\begin{align}
    \label{eq_bias2}
    \E\big[\si_l\big] &=\frac{{1}}{K }\sum_{k=1}^K\sum_{n=0}^\infty \int_\Omega\int_\Omega \frac{2n+1}{4\pi} h_k(w) {h_k(w')}S_n P_n(w\cdot w')P_l(w\cdot w')d\sigma(w)d\sigma(w')
     \\
     &=\frac{1}{  K }\sum_{k=1}^K\sum_{n=0}^\infty   \frac{2n+1}{{4\pi}}  S_n  \langle h_k\ast (P_l\cdot P_n),h_k\rangle \notag
     \\
     &=\frac{1}{  K }\sum_{k=1}^K\sum_{n=0}^\infty    (2n+1)   S_n  \sum_{n'=0}^\infty \sum_{m'=-n'}^{n'}|\widehat{h_k}(n',m')|^2
     \begin{pmatrix}
         l & n & n'\\ 0&0&0
    \end{pmatrix}^2, \notag
\end{align}
where we used \eqref{coeff-PP} and Lemma~\ref{lemma-convolution}.
We split the sum in $n'$ at $n'=L$. For $n'\ge L+1$,   applying \eqref{eq:wigner-identity} yields
\begin{multline}
    \label{eq_bigl}
    \frac{1}{  K }\sum_{k=1}^K\sum_{n=0}^\infty  (2n+1)  S_n  \sum_{n'=L+1}^\infty \sum_{m'=-n'}^{n'}|\widehat{h_k}(n',m')|^2
     \begin{pmatrix}
        l & n & n'\\ 0&0&0
    \end{pmatrix}^2
    \\ \le \frac{\|S\|_\infty}{  K }\sum_{k=1}^K     \sum_{n'=L+1}^\infty \sum_{m'=-n'}^{n'}|\widehat{h_k}(n',m')|^2 
    = \frac{\|S\|_\infty}{  K }\sum_{k=1}^K(1-\lambda_k). 
\end{multline}
For $|n-l|\leq L$,  \eqref{eq_reg} gives
$$
|S_n-S_l|\leq L\max_{\nu\in B_{L}(l)}|S_\nu-S_{\nu+1}|\leq  LM (l-L)^{-\beta}\leq 2^\beta LM l^{-\beta},
$$
where in the last step we assumed $l\ge 2L$. So, for   $n'\le L$,
\begin{align*}
    \Bigg|S_l\ -\  &\frac{1}{  K }\sum_{k=1}^K\sum_{n=0}^\infty (2n+1)  S_n  \sum_{n'=0}^L \sum_{m'=-n'}^{n'}|\widehat{h_k}(n',m')|^2
     \begin{pmatrix}
        l & n & n'\\ 0&0&0
    \end{pmatrix}^2 \Bigg|
    \\ & \le 
        \frac{S_l}{K}\sum_{k=1}^K(1-\lambda_k) 
        + \frac{1}{  K }\sum_{k=1}^K\sum_{n=0}^\infty (2n+1)  |S_n-S_l|  \sum_{n'=0}^L \sum_{m'=-n'}^{n'}|\widehat{h_k}(n',m')|^2
     \begin{pmatrix}
        l & n & n'\\ 0&0&0
    \end{pmatrix}^2
       \notag
    \\ & =  
        \frac{S_l}{K}\sum_{k=1}^K(1-\lambda_k) 
         + \frac{1}{  K }\sum_{k=1}^K\sum_{n=l-L}^{l+L} (2n+1)  |S_n-S_l|  \sum_{n'=0}^L \sum_{m'=-n'}^{n'}|\widehat{h_k}(n',m')|^2
     \begin{pmatrix}
        l & n & n'\\ 0&0&0
    \end{pmatrix}^2
    \notag
    \\ & \le
        \frac{S_l}{K}\sum_{k=1}^K(1-\lambda_k) 
        + \frac{2^\beta LMl^{-\beta}}{  K }\sum_{k=1}^K \lambda_k
        \le \frac{S_l}{K}\sum_{k=1}^K(1-\lambda_k) 
        + 2^\beta LMl^{-\beta}.\notag
\end{align*}
Joining this with \eqref{eq_bias2} and \eqref{eq_bigl}, we get
\begin{align}
\label{eq_bias3}
 |\text{Bias}(\si_l)|&\lesssim M\left( L l^{-\beta} +\Sigma_K\right).
\end{align}

\textbf{Step 2.} (Variance estimate) 
We have
\begin{align*}
  \vv(\si_l)&=
 \frac{2}{K^2}   \sum_{k,s=1}^K \begin{multlined}[t]   
       \left(\frac{4\pi}{2l+1}\right)^2     
      \\ \hspace{-.45cm}\sum_{\mu,\mu'=-l}^l  \left|\int_{\S^2}\int_{\S^2}C(d(w,w'))h_k(w)h_s(w')Y_l^\mu(w)Y_{l}^{\mu'}(w')d\sigma(w)d\sigma(w')
  \right|^2
  \end{multlined}
  \\ &= 
      \frac{2}{K^2}   \sum_{k,s=1}^K   
      \left(\frac{4\pi}{2l+1}\right)^2 
       \sum_{\mu,\mu'=-l}^l   \left(  \sum_{n=0}^\infty S_n \sum_{m=-n}^n
      \widehat{h_k Y_l^{\mu}}(n,m) \widehat{h_s Y_{l}^{\mu'}}(n,m)\right)^2
  \\ &\le \frac{4}{K^2}   \sum_{k,s=1}^K   
      \left(\frac{4\pi}{2l+1}\right)^2 
       \sum_{\mu,\mu'=-l}^l
       \begin{multlined}[t]
       \left(  \left(  \sum_{n\in B_L(l)} S_n \sum_{m=-n}^n
      \widehat{h_k Y_l^{\mu}}(n,m) \widehat{h_s Y_{l}^{\mu'}}(n,m)\right)^2\right.
      \\ +\left. \left(  \sum_{n\in B_L(l)^c} S_n \sum_{m=-n}^n
      \widehat{h_k Y_l^{\mu}}(n,m) \widehat{h_s Y_{l}^{\mu'}}(n,m)\right)^2\right)
      \end{multlined}
    \\ &\le  \frac{4}{K^2}  \left(\sum_{n,n'\in B_L(l)} S_n S_{n'} I_{n,n'} + \sum_{n,n'\in B_L(l)^c} S_n S_{n'} I_{n,n'}\right)
\end{align*}
where
\[I_{n,n'}=\sum_{m=-n}^n \sum_{m'=-n'}^{n'} \left(  \sum_{k=1}^K   
      \frac{4\pi}{2l+1}
       \sum_{\mu=-l}^l
      \widehat{h_k Y_l^{\mu}}(n,m) \widehat{h_k Y_{l}^{\mu}}(n',m')\right)^2.\]
In particular,
\begin{align}
\label{eq_splita}
  \vv(\si_l)
  \lesssim     \frac{1}{K^2}  \sup_{n\in B_{L}(l)}S_n^2 \sum_{n,n'=0}^\infty I_{n,n'} + \frac{M^2}{K^2} \sum_{n,n'\in B_{L}(l)^c} I_{n,n'}.
\end{align}
\textbf{Step 3.} (Variance main contribution) Regarding the first term of the sum in \eqref{eq_splita} we use $\chi_\Omega Y_n^m\in \text{ran}(T_{\Omega,L})$, $n\leq L$, to deduce
\begin{align}
\label{eq_varsimons2}
\notag
     \sum_{n,n'=0}^\infty I_{n,n'} &= \sum_{k,s=1}^K   \left(\frac{4\pi}{2l+1}\right)^2 
      \sum_{\mu,\mu'=-l}^l  \left(\sum_{n=0}^\infty 
      \sum_{m=-n}^n \widehat{h_k Y_l^{\mu}}(n,m) \widehat{h_s Y_{l}^{\mu'}}(n,m)\right)^2
     \\
     &=   \sum_{k,s=1}^K \left(\frac{4\pi}{2l+1}\right)^2
       \sum_{\mu,\mu'=-l}^l
       \left|\int_{\S^2}h_k h_s Y_{l}^{\mu} Y_{l}^{\mu'}d\sigma \right|^2 \notag
    \\
    & \le \lambda_K^{-2} \sum_{k,s=1}^{(L+1)^2}\lambda_k \lambda_s 
    \left(\frac{4\pi}{2l+1}\right)^2
       \sum_{\mu,\mu'=-l}^l
       \left|\int_{\S^2}h_k h_s Y_{l}^{\mu} Y_{l}^{\mu'} d\sigma\right|^2 \notag
    \\
    & = \lambda_K^{-2}
\int_{\S^2}\int_{\S^2}\left(\sum_{k=1}^{(L+1)^2}T_{\Omega,L}h_k(w) h_k(w') P_l(w\cdot w')\right)^2 d\sigma(w)d\sigma(w') \notag
    \\& = 
    \lambda_K^{-2}
\int_{\S^2}\int_{\Omega}\left(\sum_{k=1}^{(L+1)^2}\sum_{n=0}^L\sum_{m=-n}^n \langle h_k,Y_n^m\rangle Y_n^m(w) h_k(w')P_l(w\cdot w')\right)^2   d\sigma(w)d\sigma(w')\notag
\\
& = 
    \lambda_K^{-2} 
\int_{\Omega}\int_{\Omega}\left(\sum_{n=0}^L\sum_{m=-n}^n Y_n^m(w) Y_n^m(w') P_l(w\cdot w') \right)^2   d\sigma(w)d\sigma(w')  \notag
\\
& = 
    \frac{1}{(4\pi \lambda_K)^2}  
\int_{\Omega}\int_{\Omega}\left(\sum_{n=0}^L (2n+1) P_n(w\cdot w') P_l(w\cdot w') \right)^2 d\sigma(w)d\sigma(w')  \notag
\\
& \le
    \frac{|\Omega|}{8\pi \lambda_K^2}  
\int_{-1}^1\left(\sum_{n=0}^L (2n+1) P_n(t) P_l(t)\right)^2 dt.
 \end{align}
We use \eqref{eq_prod} to expand the product $P_nP_l$. Since we are assuming $l\ge 2L$,
\[2n\le 2L\le l,\]
which together with \eqref{eq_prodcoeff} gives
    \begin{align}
  a_{n,l,j}   &\le \frac{1}{l\sqrt{(j+\tfrac{1}{4})(n -j+\tfrac{1}{4})}}.\label{eq_est_a}
\end{align}
In particular,
\begin{align*}
    \sum_{n=0}^L (2n+1) P_n(x) P_l(x)&=\sum_{n=0}^L (2n+1) \sum_{j=0}^{n} a_{n,l,j}(2(n+l-2j)+1) P_{n+l-2j}(x)
    \\ &=\sum_{u\in B_L(l)}(2u+1)\sum_{\substack{|l-u|\le n \le L\\ n \equiv l-u \hspace{-6pt}\mod 2}} (2n+1) a_{n,l,\tfrac{l+n-u}{2}} P_u(x).
\end{align*}
So, by the orthogonality of the Legendre polynomials \eqref{orth-leg}
\begin{align*} 
    \int_{-1}^1\Bigg( \sum_{n=0}^L (2n+1) P_n(t) P_l(t)\Bigg)^2 dt 
     &=2 \sum_{u\in B_{L}(l)}(2u+1)\Bigg(\sum_{\substack{|l-u|\le n \le L\\ n \equiv l-u \hspace{-6pt}\mod 2}} (2n+1) a_{n,l,\tfrac{l+n-u}{2}} \Bigg)^2
    \\ 
    & \lesssim l^{-1}\sum_{u\in B_{L}(l)}\left(\sum_{n=|l-u|}^L  \frac{2n+1}{\sqrt{(2n+1)^2-(2(l-u))^2}} \right)^2
    \\    & \le l^{-1}\sum_{u\in B_{L}(l)}\left(\sqrt{2L+1}+\int_{|l-u|}^{L}  \frac{2x+1}{\sqrt{(2x+1)^2-4(l-u)^2}} dx \right)^2
    \\ & \lesssim l^{-1} \sum_{u\in B_{L}(l)}\left( \sqrt{2L+1}+\sqrt{(2x+1)^2-4(l-u)^2} \Big|_{|l-u|}^{L}\right)^2
    \\&\lesssim l^{-1} L^3,
\end{align*}
where we used the following consequence of  \eqref{eq_est_a}
\begin{align*}
(2n+1)^2-(2(l-u))^2&=(2n+1+2(l-u))(2n+1-2(l-u))\\ &=16\big((l+n-u)/2+1/4\big)\big((n-l+u)/2+1/4\big)
\\ &\le 16 (l\, a_{n,l,\tfrac{l+n-u}{2}})^{-2}.
\end{align*}
Joining this with \eqref{eq_varsimons2}, 
\begin{align}
    \label{eq_varsimons3}
     \sum_{n,n'=0}^\infty I_{n,n'}\lesssim \frac{|\Omega|L^3}{ l\lambda_K^2} .
\end{align}

\noindent \textbf{Step 4.} (Variance error term) Regarding the second term on the right-hand side of \eqref{eq_splita},  
\begin{align*}
    \sum_{n,n'\in B_{L}(l)^c}& I_{n,n'} = \left(\frac{4\pi}{2l+1}\right)^2
  \begin{multlined}[t]
         \sum_{n,n'\in B_{L}(l)^c} \sum_{m=-n}^n \sum_{m'=-n'}^{n'} \sum_{k,s=1}^K
        \\
      \sum_{\mu,\mu'=-l}^l  \widehat{h_k Y_l^\mu}(n,m) \widehat{h_s Y_{l}^{\mu'}}(n,m) \widehat{h_k Y_l^\mu}(n',m') \widehat{h_s Y_{l}^{\mu'}}(n',m')
      \end{multlined} 
      \\&\le 
       \begin{multlined}[t]
        \left(\frac{4\pi}{2l+1}
      \sum_{n\in B_{L}(l)^c} \sum_{m=-n}^n  \sum_{k=1}^K  \sum_{\mu=-l}^l |\widehat{h_k Y_l^\mu}(n,m)|^2\right)^2,
      \end{multlined}      \notag
\end{align*}
where we used that by H\"older's inequality for positive $\{b_{u,v}\}_{u,v}$,
\[\sum_{u,u',v,v'}b_{u,v}b_{u',v}b_{u,v'}b_{u',v'}\le \left(\sum_{u,u',v,v'}b_{u,v}^2b_{u',v'}^2\right)^{1/2}\left(\sum_{u,u',v,v'}b_{u',v}^2b_{u,v'}^2\right)^{1/2}\le \left(\sum_{u,v}b_{u,v}^2\right)^2.\]
Joining this with \eqref{eq_prod} and \eqref{eq:addition-theorem},
\begin{align}
     \left(\sum_{n,n'\in B_{L}(l)^c} I_{n,n'}\right)^{1/2} &\lesssim  
     \sum_{n\in B_{L}(l)^c} (2n+1)  \sum_{k=1}^K 
     \int_{\S^2}\int_{\S^2} h_k(w)h_k(w') (P_n P_l)(w\cdot w') d\sigma(w)d\sigma(w')\notag
     \\ &\lesssim
     \sum_{n\in B_{L}(l)^c}  (2n+1)  \sum_{k=1}^K
      \sum_{j=0}^{l\wedge n} a_{n,l,j} \sum_{m=-(n+l-2j)}^{n+l-2j}|\widehat{h}_k(n+l-2j,m)|^2.   \label{eq_var4}
\end{align}
Notice that $n':=n+l-2j\ge L+1$ if $n\in B_L(l)^c$, and by \eqref{eq_prodcoeff},
\begin{align*}
(2n+1)a_{n,l,j}&\le \sqrt{\frac{2n+1}{(j+\tfrac{1}{4})(l -j+\tfrac{1}{4})(n -j+\tfrac{1}{4})}}
= \frac{\sqrt{2}}{\sqrt{(l -j+\tfrac{1}{4})}}\sqrt{\frac{1}{j+\tfrac{1}{4}}+\frac{1}{n -j+\tfrac{1}{4}}}
\\ &\le \frac{4}{\sqrt{(l -j+\tfrac{1}{4})}}.
\end{align*}
So, 
\begin{align*}
    \sum_{n\in B_L(l)^c}& (2n+1) \sum_{j=0}^{l\wedge n} a_{n,l,j} \sum_{m=-(n+l-2j)}^{n+l-2j}|\widehat{h}_k(n+l-2j,m)|^2
    \\ & \le 4 \notag
    \sum_{n\in B_L(l)^c} \sum_{j=0}^{l\wedge n}(l-j+\tfrac{1}{4})^{-1/2}   \sum_{m=-(n+l-2j)}^{n+l-2j}|\widehat{h}_k(n+l-2j,m)|^2
    \\ & \le 8 \notag
    \sum_{j=0}^{l}(l-j+\tfrac{1}{4})^{-1/2}  \sum_{n'= L+1}^\infty  \sum_{m=-n'}^{n'}|\widehat{h}_k(n',m)|^2
     \\ & \le 8 \notag
    \Big(2+\int_{0}^{l}(x+\tfrac{1}{4})^{-1/2}\,dx\Big)    (1-\lambda_k) 
 \le 32\sqrt{l}  (1-\lambda_k). \notag
\end{align*}
Joining this with \eqref{eq_var4},
\begin{align}
\label{eq_var7}
   \sum_{n,n'\in B_{L}(l)^c} I_{n,n'}&\lesssim  lK^2\Sigma_K^2. 
\end{align}
\textbf{Step 5.} (Conclusion) Joining  \eqref{eq_splita}, \eqref{eq_varsimons3} and \eqref{eq_var7} gives
\begin{align*}
  \vv(\si_l) \lesssim  \sup_{ n\in B_{L}(l)}S_n^2 \frac{ |\Omega|L^3 }{K^2\, l \lambda_K^2} +M^2 l\Sigma_K^2
  . \notag
\end{align*}
From this, \eqref{eq_bias3} and the fact that $S_n\lesssim M\min\{1,l^{1-\beta}\}$ provided that $n\gtrsim l$, we get \eqref{eq_mse2}. 
\end{proof}

\section{Spectral estimates}\label{sec_spec}

To prove  Theorem~\ref{thm:concentration-intro} we took inspiration from the techniques established in  \cite{KaRoDa} which relied on the observation that the Fourier concentration matrix has a  low-rank displacement structure. This is achieved by choosing the operators $A_1,A_2$ in Lemma~\ref{lemcirc} to be multiplication operators with a linear symbol. In our case we have to choose higher order polynomials as multiplication symbols and combine this with a domain decomposition of $\Omega$. 

We postpone the proof of Theorem~\ref{thm:concentration-intro} to the appendix. However, to illustrate the overall proof ideas we shortly prove a greatly simplified version of Theorem~\ref{thm:concentration-intro} which allows us to circumvent many of the technicalities of the main argument. The auxiliary results from Lemma~\ref{lemcd},  and Proposition~\ref{propconc} will be part of both the proof of Theorem~\ref{thm:concentration-intro} and the one of Proposition~\ref{thm:concentration-cap}.
\begin{proposition}\label{thm:concentration-cap}

    Let $\Omega=C_\alpha(x)$ be a  spherical cap with polar angle $0<\alpha<\pi$ and center $x\in\S^2$. Let $L\in\N$ and $0<\varepsilon<\tfrac{1}{2}$. Then,
    \begin{align}\label{eq:thm-conc-cap}
        \#\big(\sigma(T_{\Omega,L})\cap (\varepsilon,1-\varepsilon)\big)
  \lesssim 
L\,  \log \left(\frac{1}{\varepsilon  }\right)\, \log\left(2+ \frac{L^2\min\{\alpha,\pi-\alpha\}}{\varepsilon}\right).
    \end{align}
\end{proposition}

Let us first rewrite the integral kernel of the projection $\Pi_L$ by means of the Christoffel-Darboux formula for the associated Legendre functions.
 
\begin{lemma}\label{lemcd}
    For $ L\ge 1$ and $w\in \S^2$, the integral kernel $K_L$ of $\Pi_L$ can be written as
\begin{align*}
    K_L(x,y)
    =\frac{1}{\langle x-y, w\rangle}\sum_{m=-L}^L (f_{m,0}(x)g_{m,0}(y)+f_{m,1}(x)g_{m,1}(y)),\qquad x,y\in\S^2,
\end{align*}
for some functions $f_{m,j},g_{m,j}:\S^2\to \R.$
\begin{proof}
First note that 
$$
K_L(x,y)=\sum_{l=0}^L\sum_{m=-l}^lY_l^m(x)Y_l^m(y)=\sum_{m=-L}^L\sum_{l=|m|}^L Y_l^m(x)Y_l^m(y).
$$
We apply the Christoffel-Darboux formula  \eqref{christoffel-darboux} to the second sum (which we write out explicitly only for $m=0$ as the other cases are analogous): 
\begin{align*}
    \sum_{l=0}^L& Y_l^0(x)Y_l^0(y)=\frac{1}{4\pi}\sum_{l=0}^L { (2l+1)}P_l(\cos\theta_x)P_l(\cos\theta_y)
    \\
    &={\frac{L+1}{4\pi}\,}\frac{P_{L+1}(\cos\theta_x)P_L(\cos\theta_y)-P_{L}(\cos\theta_x)P_{L+1}(\cos\theta_y)}{\cos\theta_x-\cos\theta_y}.
\end{align*}
As $\cos\theta_x=\langle x,e_3\rangle $ we deduce that 
$$
K_L(x,y)
    =\frac{1}{\langle x-y, e_3\rangle}\sum_{m=-L}^L  (f_{m,0}(x)g_{m,0}(y)+f_{m,1}(x)g_{m,1}(y))
    $$
    for some functions $f_{m,j},g_{m,j}:\S^2\to\R.$
    Finally, as the space generated by the spherical harmonics of fixed degree is rotationally invariant, we may choose any rotation $R$ that maps $w$ to $e_3$ to obtain
    \begin{align*}
    K_L(x,y)&=K_L(Rx,Ry)=\frac{1}{\langle Rx-Ry, e_3\rangle}\sum_{m=-L}^L  (f_{m,0}(Rx)g_{m,0}(Ry)+f_{m,1}(Rx)g_{m,1}(Ry))
    \\ &=\frac{1}{\langle x-y,w\rangle}\sum_{m=-L}^L (f_{m,0}(Rx)g_{m,0}(Ry)+f_{m,1}(Rx)g_{m,1}(Ry)).\qedhere
    \end{align*}
\end{proof}
\end{lemma}

\begin{proposition}\label{propconc}
    Let $E_1,E_2\subseteq \S^2$ be measurable sets,  $[c_1, c_2]$, $[d_1, d_2]$ two disjoint intervals, 
    and $p(x)=p_1(x_1)+p_2(x_2)+p_3(x_3)$ a real polynomial such that
    \begin{align*}
        p(E_1)\subseteq [c_1, c_2], \qquad \text{and}
        \qquad p(E_2)\subseteq [d_1, d_2].
    \end{align*}
    Then, for $L\ge 1$ and $k\in \N$, 
    \begin{align*}
        \sigma_{\nu k+1}(\chi_{E_2} \Pi_L\chi_{E_1}) \le 2 \exp\Big(-\frac{\pi^2k}{\log(16\gamma)}\Big),
\end{align*}
    where $\nu=2(2L+1)d$, $d=\deg p_1+\deg p_2+\deg p_3$ and
    \begin{align*}
        \gamma = \frac{
(d_1 - c_1)(d_2 - c_2)}{
(d_2 - c_1)(d_1 - c_2)}.
    \end{align*}
    Moreover, the result holds for polynomials $p(x)=p_1(\langle x,u\rangle)+p_2(\langle x,v\rangle)+p_3(\langle x,w\rangle)$ for any orthonormal basis $\{u,v,w\}$.
\end{proposition}

\begin{remark}
This result can be generalized to any real polynomial $p$, albeit with a worse dependence on the degree.
\end{remark}

\begin{proof}[Proof of Proposition \ref{propconc}]
We will use Lemma \ref{lemcirc}. 
For $k=1,2$, let $A_k :L^2(E_k)\to L^2(E_k)$ be the (self-adjoint) operators given by
\[A_k f(x)=p(x)f(x),  \qquad  f\in L^2(E_k).\]
Notice that if $\lambda \notin \overline{p(E_1)}$, then $A_1-\lambda I$ is invertible. So, 
$\sigma(A_1)\subseteq \overline{p(E_1)}\subseteq [c_1,c_2]$. Similarly, 
$\sigma(A_2)\subseteq [d_1,d_2]$.

Let us first assume that $\{u,v,w\}=\{e_1,e_2,e_3\}$ and  write $p_i(x_i)=\sum_{n=0}^{d_i} a_{n,i} x_i^n$. Using Lemma~\ref{lemcd} three times with $w$ equal to each canonical vector, the kernel of $A_2\chi_{E_2} \Pi_L\chi_{E_1}-\chi_{E_2} \Pi_L\chi_{E_1} A_1$ can be written as
\begin{align*}
    \chi_{E_2}(x)(p(x)-p(y)&)  K_L(x,y)\chi_{E_1}(y)
     \\&= \sum_{i=1}^3\sum_{n=1}^{d_i} a_{n,i} \chi_{E_2}(x)(x_i^{n}-y_i^n)K_L(x,y)\chi_{E_1}(y)
     \\ &= \sum_{i=1}^3\sum_{n=1}^{d_i} a_{n,i} \sum_{m=-L}^L \sum_{j=1}^2 \chi_{E_2}(x){f_{m,j,i}}(x)  \sum_{s=0}^{n-1}x_i^s y_i^{n-1-s}g_{m,j,i}(y)\chi_{E_1}(y)
     \\ &= \sum_{i=1}^3\sum_{s=0}^{d_i-1} \sum_{m=-L}^L \sum_{j=1}^2 \chi_{E_2}(x)f_{m,j,i}(x) x_i^s \Big(\sum_{n=s+1}^{d_i} a_{n,i}y_i^{n-1-s}\Big)g_{m,j,i}(y)\chi_{E_1}(y).
\end{align*}
In particular, $A_2\chi_{E_2} \Pi_L\chi_{E_1}-\chi_{E_2} \Pi_L\chi_{E_1} A_1$ has rank at most $\nu=2(2L+1)d$. The result now follows from applying Lemmas \ref{lemcirc} and \ref{lemzolo} and the fact that
\begin{align*}
    \|\chi_{E_2} \Pi_L\chi_{E_1}\|^2\le \|\chi_{E_1^c} \Pi_L\chi_{E_1}\|^2=\|T_{E_1,L}-T_{E_1,L}^2\|\le \frac{1}{4}.
\end{align*}
The proof for a general orthonormal basis is analogous.
\end{proof}

\begin{corollary}\label{corcap}
  For every $0<\alpha<\beta<\pi$, $L\ge 1$ and $x_0\in\S^2$,
    \begin{align}\label{eq:coro-conc-cap}
     \sigma_{2(2L+1) k+1}(\chi_{C_\alpha(x_0)} \Pi_L\chi_{C_{\beta}(x_0)^c}) \le 2 \exp\left(-\frac{\pi^2k}{\log\Big(\frac{8\pi \beta}{\beta-\alpha} \Big)}\right).
    \end{align}
\end{corollary}
\begin{proof}
    Assume without loss of generality that $x_0=e_3$. Define the polynomial
$$
p(x)=1-x_3=2\sin^2(\tfrac{1}{2}\arccos(\langle x,e_3\rangle )).$$
One has
\begin{align*}
    p(C_\alpha(e_3))\subseteq \big[0,2\sin^2\left(\tfrac{\alpha}{2}\right)\big], \qquad \text{and} \qquad
    p(C_\beta(e_3)^c)\subseteq \big[2\sin^2\left(\tfrac{\beta}{2}\right),2\big].
\end{align*}
By Proposition~\ref{propconc},
 \begin{align*}
 \sigma_{2(2L+1)k+1}(\chi_{C_\alpha(e_3)}\Pi_L\chi_{C_\beta(e_3)^c})\le 2\, \text{exp}\left(-\frac{\pi^2k}{\log\left(16\gamma\right)}\right),
 \end{align*}
where
\begin{align*}
    \gamma=\frac{\sin^2\left(\tfrac{\beta}{2}\right)\cos^2\left(\tfrac{\alpha}{2}\right)}{\sin^2\left(\tfrac{\beta}{2}\right)-\sin^2\left(\tfrac{\alpha}{2}\right)}.
\end{align*}
Using $\sin^2(s)-\sin^2(t)=\sin(s+t)\sin(s-t)$, and $\sin(t)\ge 2t/\pi,\ 0\le t\leq \pi/2$, we deduce
$$
\sin^2 \left( \tfrac{\beta}{2}\right)-\sin^2\left( \tfrac{\alpha}{2}\right)=\sin\left(\tfrac{1}{2}(\beta+\alpha)\right) \sin\left( \tfrac{1}{2}(\beta-\alpha)\right)\geq \sin \left( \tfrac{\beta}{2}\right)\cos \left( \tfrac{\alpha}{2}\right)\frac{\beta-\alpha}{\pi}.
$$
The result follows from the fact that
\begin{gather*}
    \gamma\le \frac{\pi\sin \left( \tfrac{\beta}{2}\right)\cos \left( \tfrac{\alpha}{2}\right)}{\beta-\alpha}\le \frac{\pi \beta}{2(\beta-\alpha)}. \qedhere
\end{gather*}
\end{proof}

These auxiliary results allow us  to prove the spectral deviation bound for spherical caps.

\begin{proof}[Proof of Proposition~\ref{thm:concentration-cap}]
Since the space generated by the spherical harmonics of fixed degree is rotationally invariant and since 
$$
\#\big(\sigma(T_{\Omega,L})\cap (\varepsilon,1-\varepsilon)\big)=
\#\big(\sigma(T_{\Omega^c,L})\cap (\varepsilon,1-\varepsilon)\big),
$$
we may assume without loss of generality  that $0<\alpha\leq \pi/2$ and that the center of the spherical cap is the north pole $e_3$. 

We take $0<\delta<1$ to be specified later and define $\Omega_1=C_{(1-\delta)\alpha}(e_3)$ and $\Omega_2=\Omega\setminus \Omega_1$.

An application of Corollary~\ref{corcap} thus yields
\begin{equation}\label{eq:sigma-cap}
\sigma_{2(2L+1)k+1}(\chi_{\Omega_1}\Pi_L\chi_{\Omega^c})\le 2\, \text{exp}\left(-\frac{\pi^2k}{\log\left(\tfrac{ 8\pi}{\delta}\right)}\right).
\end{equation}
Moreover, note that the estimate $\cos(s)-\cos(t)\leq t-s,\ 0\leq s\le t\le\pi$, implies that 
$$
 |\Omega_2|=2\pi\big(\cos\big((1-\delta)\alpha\big)-\cos(\alpha)\big)\leq 2\pi \delta\alpha.
$$
So,
\begin{align}\label{eq:norm-cap} 
    \|\chi_{\Omega_2} \Pi_L\chi_{\Omega^c}\|^2&\le \int_{\Omega_2} \int_{\S^2} |K_L(x,y)|^2 d\sigma(x) d\sigma(y)
    = |\Omega_2|  \sum_{l=0}^L \frac{2l+1}{4\pi}
   \le  \frac{ \alpha\delta (L+1)^2 }{2}. 
\end{align}
Notice that 
$\chi_\Omega \Pi_L\chi_{\Omega^c}=\chi_{\Omega_1} \Pi_L\chi_{\Omega^c}+\chi_{\Omega_2} \Pi_L\chi_{\Omega^c}$ and that 
$$
(\chi_\Omega \Pi_L\chi_{\Omega^c})^\ast\chi_\Omega \Pi_L\chi_{\Omega^c}=(\chi_{\Omega_1} \Pi_L\chi_{\Omega^c})^\ast\chi_{\Omega_1} \Pi_L\chi_{\Omega^c}+(\chi_{\Omega_2} \Pi_L\chi_{\Omega^c})^\ast\chi_{\Omega_2} \Pi_L\chi_{\Omega^c}.
$$
An application of Weyl's inequality thus shows that
\begin{align}\label{eq:lambda_cap}
\notag \lambda_{2(2L+1)k+1}(T_{\Omega,L}-T_{\Omega,L}^2)&=\sigma_{2(2L+1)k+1}(\chi_\Omega \Pi_L\chi_{\Omega^c})^2\\ &\leq \sigma_{2(2L+1)k+1}(\chi_{\Omega_1} \Pi_L\chi_{\Omega^c})^2+\|\chi_{\Omega_2} \Pi_L\chi_{\Omega^c}\|^2. 
\end{align}
Now we set 
$$
k=\left\lceil\frac{1}{\pi^2}\log\left(\frac{8}{\varepsilon}\right)\log\left(\frac{8\pi}{\delta}\right)\right\rceil,\qquad \text{and}\qquad \delta=\min\left\{\frac{\varepsilon}{2\alpha (L+1)^2},\frac{1}{2}\right\}.
$$
Combining the estimates \eqref{eq:sigma-cap}, \eqref{eq:norm-cap} and \eqref{eq:lambda_cap},
$$
\lambda_{2(2L+1)k+1}\big(T_{\Omega,L}-T_{\Omega,L}^2\big)\leq \frac{\varepsilon}{2}\leq \varepsilon(1-\varepsilon).
$$
Since  there is an injective mapping $m:\N\to\N$ such that $$\lambda_{n}\big(T_{\Omega,L}-T_{\Omega,L}^2\big)=\lambda_{m(n)}(T_{\Omega,L})-\lambda_{m(n)}(T_{\Omega,L})^2,$$
it follows from the estimate above that $\lambda_{m(n)}(T_{\Omega,L})\notin (\varepsilon,1-\varepsilon)$ for every $n\ge 2(2L+1)k+1$, which concludes the proof.
\end{proof} 
To establish bounds on $\Sigma_K$ in Proposition~\ref{prop:MSE-2} we need to find $K$  such that $1-\lambda_k$ is small for all $k\leq K$. This is the content of the following consequence of Theorem \ref{thm:concentration-intro} (or Proposition~\ref{thm:concentration-cap} for spherical caps). We postpone its proof to the appendix.
  \begin{corollary}\label{coreig}
            Let $\Omega\subseteq\S^2$ be admissible with parameters $C_\Omega,\alpha_\Omega$. Let $ L\in\N$ and $0<\varepsilon<\tfrac{1}{2}$. There exists an absolute constant $D\ge 1$ such that  if 
  \begin{align}
      \label{eq:rangen}
      1\le n\le \frac{|\Omega|(L+1)^2}{4\pi} -  D\, \frac{  L|\partial\Omega|}{\alpha_\Omega}\, \log^3\left(\frac{eLC_\Omega |\partial \Omega| }{\alpha_\Omega\varepsilon  }\right),
  \end{align}
  then,
  \[1-\lambda_n\le\varepsilon.\]
    \end{corollary}

 \section{Proof of the main results}

The following result is a more quantitative restatement of Theorem~\ref{th_3} with  explicit dependence on $\Omega$. 
\begin{theorem}\label{th_3_plus}
Let $\Omega \subset \S^2$ be an admissible domain with parameters $\alpha_\Omega$ and $C_\Omega$. Consider $S \in \mathcal{F}_\beta(M)$, $L\in\N$, $l\ge 2L$ and $1\le K\le (L+1)^2$. Then the Simons--Dahlen--Wieczorek estimator satisfies 
\begin{align}\label{eq:msemain2}
    \emph{MSE}&\big(\si_l\big) 
 \lesssim 
    M^2 \Big[\tfrac{|\Omega|L^3}{K^2}\min\{l^{-1},l^{1-2\beta}\}+L^2l^{-2\beta}+lC^2L^2\exp\Big(-\tfrac{2}{(CL)^{1/3}}\Big({\tfrac{(L+1)^2|\Omega|}{4\pi}- K}\Big)^{1/3}\Big)\Big],
\end{align}
where $C=\tfrac{|\partial \Omega|}{\alpha_\Omega}\max\{C_\Omega,D\}$ and $D>0$ is an absolute constant.

In particular, the parameter calibration
\begin{align*}
    \gamma^{-1}L_0\le L\le \gamma L_0
    \qquad \text{and}\qquad \tfrac{(L+1)^2|\Omega|}{8\pi}\le K\le \tfrac{(L+1)^2|\Omega|}{4\pi}- \gamma^{-1} L\log^4 l, 
    \intertext{where,}
    \gamma> 1, 
     \qquad \text{and}\qquad L_0= \begin{cases}
         \log(l)^5 & \text{ if } 0<\beta\le \frac{1}{2}
        \\   |\Omega|^{-1/3}l^{(2\beta-1)/3} & \text{ if } \frac{1}{2}< \beta\le 1 
        \\  |\Omega|^{-1/3} l^{1/3} & \text{ if } 1< \beta
    \end{cases},
\end{align*}
 gives the (almost) optimal rates
\begin{align}\label{eq_th3_mse_opt2}
    \emph{MSE}\big(\si_l\big) 
&\lesssim (\gamma M)^2 \,
\begin{cases}
           l^{-2\beta}\log(l)^{10}  & \text{ if } 0<\beta\le \frac{1}{2}
        \\ |\Omega|^{-\tfrac{2}{3}}l^{-\tfrac{2}{3}-\tfrac{2}{3}\beta} & \text{ if } \frac{1}{2}< \beta\le 1 
        \\ |\Omega|^{-\tfrac{2}{3}} l^{\tfrac{2}{3}-2\beta} & \text{ if } 1< \beta
    \end{cases}
 ,
\end{align}
valid for $l\ge l_0(\Omega,\beta,\gamma)$. 
\end{theorem}

\begin{proof}[Proof of Theorems \ref{th_3} and \ref{th_3_plus}]
    Let $D$ be as in Corollary \ref{coreig} and define
\begin{align*}
    \varepsilon=\frac{eLC_\Omega|\partial\Omega|}{\alpha_\Omega}\exp\left(-\left(\frac{\tfrac{(L+1)^2|\Omega|}{4\pi}-K}{\tfrac{D L |\partial\Omega|}{\alpha_\Omega}}\right)^{1/3}\right).
\end{align*}
    We assume first that $\varepsilon<1/2$. By Corollary \ref{coreig},
    \[1-\lambda_n\le \varepsilon, \qquad 1\le n\le K.\]
    In particular, by Proposition \ref{prop:MSE-2},
    \begin{align*}
    \text{MSE}\big(\si_l\big)
    &\lesssim  
    M^2\, \left(\frac{\min\{l^{-1},l^{1-2\beta}\} |\Omega|L^3}{K^2 }+\frac{L^2}{l^{2\beta}}+ l\varepsilon^2\right)
    .
\end{align*}
Choosing $C(\Omega)=\tfrac{|\partial \Omega|}{\alpha_\Omega}\max\{C_\Omega,D\}$ proves \eqref{eq:msemain2} for $\varepsilon<1/2$. Suppose now that $\varepsilon\ge 1/2$ (under this condition the theorem provides no useful information, we check it to state \eqref{eq:msemain2} as a single unconditional inequality). In this case,
\begin{align*}
    \tfrac{(L+1)^2|\Omega|}{4\pi}-K&=\frac{D L |\partial\Omega|}{\alpha_\Omega}\log^3\left(\frac{eLC_\Omega|\partial\Omega|}{\alpha_\Omega\varepsilon}\right)\le \frac{D L |\partial\Omega|}{\alpha_\Omega}\log^3\left(\frac{2eLC_\Omega|\partial\Omega|}{\alpha_\Omega}\right)
    \\ &\le C(\Omega)L \log^3\left(2eC(\Omega)L\right).
\end{align*}
In particular,
\[  (2e)^{-1} 
\le C(\Omega)L \exp\left(-\left(\frac{\tfrac{(L+1)^2|\Omega|}{4\pi}-K}{C(\Omega) L}\right)^{1/3}\right).\]
So, \eqref{eq:msemain2} follows from the crude bound 
$\text{MSE}(\si_l)\lesssim M^2.$ Indeed,   $S_l\lesssim M$. Proceeding as in the proof of Proposition \ref{prop:MSE-2}, from \eqref{eq_bias2},
\begin{align*}
    \E\big[\si_l\big]\lesssim \frac{M}{  K }\sum_{k=1}^K \sum_{n'=0}^\infty \sum_{m'=-n'}^{n'}|\widehat{h_k}(n',m')|^2=\frac{M}{  K }\sum_{k=1}^K 1=M.     
\end{align*}
Similarly, from \eqref{eq_splita}, \eqref{eq_varsimons2} and the orthogonality of $\{h_k\}_k$,
\begin{align*}
    \vv(\si_l)
  &\lesssim     \frac{M^2}{K^2}    \sum_{k,s=1}^K \left(\frac{4\pi}{2l+1}\right)^2
       \sum_{\mu,\mu'=-l}^l
       \left|\int_{\S^2}h_k h_s Y_{l}^{\mu} Y_{l}^{\mu'}d\sigma \right|^2
       \\ &\le \frac{M^2}{K^2}    \sum_{k=1}^K \left(\frac{4\pi}{2l+1}\right)^2
       \sum_{\mu,\mu'=-l}^l
      \int_{\S^2} \left|h_k Y_{l}^{\mu} Y_{l}^{\mu'}\right|^2d\sigma
      \\ &=\frac{M^2}{K^2}    \sum_{k=1}^K 
      \int_{\S^2} \left|h_k\right|^2d\sigma=\frac{M^2}{K}. 
\end{align*}
In particular,
\[\text{MSE}(\si_l)\lesssim S_l^2+\E\big[\si_l\big]^2+\vv(\si_l)\lesssim M^2.\]

It remains to check the parameter calibration. For $l$ sufficiently large, $l\ge 2L$ and the ranges for choosing $L$ and $K$ are non-empty. The last term in \eqref{eq:msemain2} is $O(l^{-n})$ for every $n\in\N$. Regarding the other terms, we use that $K\simeq L^2|\Omega|$ for
$l$ sufficiently large.
A straightforward computation now gives \eqref{eq_th3_mse_opt2}.
\end{proof}

\begin{proof}[Proof of Theorem \ref{th_1}]
The lower bounds follow from  Proposition \ref{proplow} while the upper bounds follow from Theorem \ref{th_3}.
\end{proof}

\begin{proof}[Proof of Theorem \ref{th_2}]
The lower bounds follow from Propositions \ref{proplow} and \ref{proplow2}, while the upper bounds follow from Proposition \ref{propthick} and Theorem \ref{th_3}.
\end{proof}

\appendix
\section{Proof of Theorem~\ref{thm:concentration-intro}}
\begin{lemma}\label{lem:angles}
    For $0\le2\alpha\le\beta\le\pi/2$, $x=(\sin\beta,0,\cos\beta)$ and $\gamma=\cos^{-1}(\tfrac{8\pi-1}{8\pi+1})$,
    \[\{(\sin\theta\cos\varphi,\sin\theta\sin\varphi,\cos\theta)\in\S^2:  (\theta,\varphi)\in[\ 2\alpha, \beta]\times[-\gamma, \gamma] \}\subseteq C_{\beta-\alpha}(x).\]
\end{lemma}

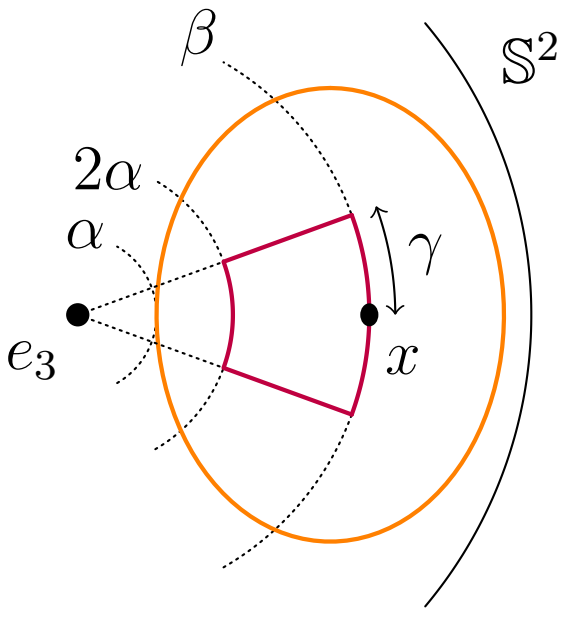
\begin{figure}[ht]

\begin{tikzpicture}
\draw[domain=-40:40, samples=100, line cap=round] plot ({3*cos(\x )}, {3*sin(\x )});
\draw[densely dotted, domain=-60:60, samples=100, line cap=round] plot ({3*sin(10)*cos(\x )}, {3*sin(10)*sin(\x )});
\draw[densely dotted, domain=-60:60, samples=100, line cap=round] plot ({3*sin(20)*cos(\x )}, {3*sin(20)*sin(\x )});
\draw[thick,purple, domain=-20:20, samples=100, line cap=round] plot ({3*sin(20)*cos(\x )}, {3*sin(20)*sin(\x )});
\draw[densely dotted, domain=-60:60, samples=100, line cap=round] plot ({3*sin(40)*cos(\x )}, {3*sin(40)*sin(\x )});
\draw[thick,purple, domain=-20:20, samples=100, line cap=round] plot ({3*sin(40)*cos(\x )}, {3*sin(40)*sin(\x )});
\draw[<->, domain=0:20, samples=100] plot ({2.1*cos(\x )}, {2.1*sin(\x )});

\draw[thick, orange, domain=0:360, samples=100, line cap=round] plot ({3*sin(30)*cos(40)*sin(\x )+3*sin(40)*cos(30)}, {3*sin(30)*cos(\x )});

\draw[densely dotted, domain=0:1, samples=100, line cap=round] plot ({cos(20)*\x}, {sin(20)*\x });
\draw[densely dotted, domain=0:1, samples=100, line cap=round] plot ({cos(20)*\x}, {-sin(20)*\x });
\draw[thick,purple, domain=1.03:1.93, samples=100, line cap=round] plot ({cos(20)*\x}, {sin(20)*\x });
\draw[thick,purple, domain=1.03:1.93, samples=100, line cap=round] plot ({cos(20)*\x}, {-sin(20)*\x });

\node at (-0.3,-0.3) {$e_3$};
\draw[fill] (0,0) circle [radius=0.07];

\node at (2.15,-0.3) {$x$};
\fill ({sin(40)*3},0) ellipse (0.06 and 0.076);

\node at (0.8,2*0.866+0.1) {$\beta$};
\node at (0.2,1*0.866+0.1) {$2\alpha$};
\node at (0.05,0.5*0.866+0.1) {$\alpha$};
\node at (2.3,0.4) {$\gamma$};
\node at (3,1.7) {$\S^2$};

\end{tikzpicture}
\caption{Schematic illustration of Lemma \ref{lem:angles}.}
\end{figure}

\begin{proof}
    It suffices to check that for $(\theta,\varphi)\in[\ 2\alpha, \beta]\times[-\gamma, \gamma],$
    \[\sin\theta\cos\varphi\sin\beta+\cos\theta\cos\beta\ge \cos(\beta-\alpha).\]
    First notice that 
    \begin{align*}
        \sin\theta\cos\varphi\sin\beta+\cos\theta\cos\beta
    &\ge\sin\theta\cos\gamma\sin\beta+\cos\theta\cos\beta.
    \end{align*}
    An easy computation shows that the right-hand side is concave in $(2\alpha,\beta)$ as a function of $\theta$. So, it suffices to separately check the endpoints $\theta=2\alpha,\beta$. For $\theta=\beta$,
    \begin{align*}
        \cos\gamma\sin^2\beta+\cos^2\beta&\ge 1-(1-\cos\gamma)\beta^2\ge \cos(\beta/2)\ge \cos(\beta-\alpha),
    \end{align*}
    where we used that $\cos x\le 1-x^2/\pi$ for $0\le x\le \pi/2$ and $1-\cos\gamma\le (4\pi)^{-1}$. For $\theta=2\alpha$,
    \begin{align*}
        \cos\gamma\sin(2\alpha)\sin\beta+&\cos(2\alpha)\cos\beta
        = \frac{1+\cos\gamma}{2}\cos(\beta-2\alpha)+\frac{1-\cos\gamma}{2}\cos(\beta+2\alpha)
        \\ &=\cos(\beta-\alpha)+\frac{1+\cos\gamma}{2}\int_{\beta-2\alpha}^{\beta-\alpha}\sin t \, dt 
        -\frac{1-\cos\gamma}{2}\int_{\beta-\alpha}^{\beta+2\alpha}\sin t \, dt
        \\ &\ge\cos(\beta-\alpha)+\frac{1+\cos\gamma}{\pi}\int_{\beta-2\alpha}^{\beta-\alpha} t \, dt 
        -\frac{1-\cos\gamma}{2}\int_{\beta-\alpha}^{\beta+2\alpha} t \, dt
        \\ &\ge\cos(\beta-\alpha)+\frac{1+\cos\gamma}{\pi}\left(\alpha \beta-\tfrac{3}{2}\alpha^2\right)
        -\frac{1-\cos\gamma}{2}\left(3\alpha \beta+\tfrac{3}{2}\alpha^2\right)
        \\ &\ge\cos(\beta-\alpha)+\left(\frac{1+\cos\gamma}{4\pi}
        -2(1-\cos\gamma)\right)\alpha \beta= \cos(\beta-\alpha). \qedhere
    \end{align*}
\end{proof}

\begin{proof}[Proof of Theorem~\ref{thm:concentration-intro}]
\textbf{Step 1.} (Domain decomposition) 
First we decompose $\Omega$ according to the distance to $\partial\Omega$. 
Set $C_i=C_{\eta_i/2}(x^{(i)})$ and define
\begin{align*}
\Omega_{0}&=\Omega\cap\bigcup_{i\in I}C_i, \qquad\text{and}
    \\ \Omega_1&=\left\{x\in\Omega\smallsetminus\Omega_{0}: \ \dd(x,\partial\Omega)\le \tfrac{\pi}{4}\right\}
    \\ \Omega_2&=\Omega\smallsetminus (\Omega_0 \cup \Omega_1)
\end{align*}
By the Vitali covering lemma, we can cover $\Omega_2$ with caps $\widetilde{C}_j=C_{\tfrac{\pi}{4}}(y^{(j)})$ where $y^{(j)}\in\Omega_2$ and $j\in J$ with $\#J$ bounded by an absolute constant. Next, we cover $\Omega_1$ with sets
\[\Omega_{1,i}=\left\{x\in\Omega_1: \dd(x,\partial\Omega)=\dd\big(x,\partial\Omega\cap
C_{\tfrac{\eta_i}{4}}(x^{(i)})
\big)\right\},\qquad i\in I.\]
For $i\in I$, divide the sphere using great circles passing through $x^{(i)}$ at fixed angle $2\pi/n_0$, where $n_0=\lceil \tfrac{4\pi}{\gamma}\rceil$ and $\gamma$ is as in Lemma \ref{lem:angles}. Denote each spherical lune by $L_{i,n}$ and retain the indices $n\in N_i\subseteq \{1,\ldots,n_0\}$ for which $\Omega_{1,i}\cap L_{i,n}\neq \varnothing$. For $n\in N_i$, let $z^{(i,n)}\in \overline{\Omega_{1,i}\cap L_{i,n}}$ be at maximum distance  from $x^{(i)}$ and denote $C_{i,n}=C_{\dd(z^{(i,n)},x^{(i)})-\eta_{i}/4}(z^{(i,n)})$. By Lemma~\ref{lem:angles},
\[ \Omega_{1,i}\cap L_{i,n}\subseteq C_{i,n}\subseteq \Omega,\qquad i\in I, n\in N_i.\]
Fix partitions $\{\Omega_{0,i}\}_{i}, \{\Omega_{1,i,n}\}_{i,n}$ and $ \{\Omega_{2,j}\}_{j}$ of $\Omega_0$, $\Omega_1$ and $\Omega_2$ such that $\Omega_{0,i}\subset C_{i}$, $\Omega_{1,i,n}\subseteq C_{i,n}$ and $\Omega_{2,j}\subseteq \widetilde{C}_j$.

Additionally, we split $\Omega_{0,i}$ into two sets
\begin{align*}
    \Omega_{0,i}^+&=\Omega_{0,i}\cap \pi_{x^{(i)}}^{-1}\{u\in\R^2: u_1\ge 0\}, \qquad \text{and}
    \\ \Omega_{0,i}^-&=\Omega_{0,i}\cap \pi_{x^{(i)}}^{-1}\{u\in\R^2: u_1\le 0\},
\end{align*}
where $\pi_{x^{(i)}}$ is as in Definition \ref{defad}. For every $i\in I$, we also decompose $\Omega^c$ as
\begin{align*}
    E_i^0&=\Omega^c\cap
    C_i^c,
    \\ E_i^+&=\Omega^c \cap  C_i
    \cap \pi_{x^{(i)}}^{-1}\{u\in\R^2: u_1\ge 0\},  \qquad \text{and}
    \\E_i^-&=\Omega^c \cap C_i
    \cap \pi_{x^{(i)}}^{-1}\{u\in\R^2: u_1\le 0\}.
\end{align*}

\textbf{Step 2.} (Weyl argument) For sets $E,F\subseteq\S^2$,
denote 
\[H_{E,F}=\chi_E\Pi_L\chi_F.\]
Let $E\subseteq E'$ and $F\subseteq F'$. Since
\[\|H_{E,F}f\|^2\le \|H_{E',F}f\|^2, \qquad f\in L^2(\S^2),\]
and $H_{E,F}^*=H_{F,E}$,
\begin{align}\label{eq:singularbound}
\sigma_k(H_{E,F})\le\sigma_k(H_{E',F})=\sigma_k(H_{F,E'})\le\sigma_k(H_{F',E'})=\sigma_k(H_{E',F'}).
\end{align}
For $k_1,k_2\in \N$ to be determined, define $k_0=3k_1+2k_2$ and
\begin{align}
    \label{eq:eigen_num}
    M=k_0\#I +k_1n_0\#I+k_1\#J.
\end{align}
Also write $\varepsilon_k=\sup_{\alpha\in (0,\pi)}\sigma_{k+1}^2(H_{C_\alpha(x),C_\alpha(x)^c})$.
By Weyl's inequality and \eqref{eq:singularbound},
\begin{equation}
\begin{aligned}
    \label{eq:weyl-poinc}
    \sigma_{M+1}^2&(H_{\Omega,\Omega^c})\le \sum_{j\in J} \sigma_{k_1+1}^2(H_{\Omega_{2,j},\Omega^c})+\sum_{i\in I} \sum_{n\in N_i}  \sigma_{k_1+1}^2(H_{\Omega_{1,i,n},\Omega^c})+ \sum_{i\in I} \sigma_{k_0+1}^2(H_{\Omega_{0,i},\Omega^c})
     \\ &\le (\# J+n_0\#I) \varepsilon_{k_1}+ \sum_{i\in I} \sigma_{k_0+1}^2(H_{\Omega_{0,i},\Omega^c}) 
 \end{aligned}
 \end{equation}
 Regarding the sum on the right-hand side,
 \begin{align*}   
    \sigma_{k_0+1}^2&(H_{\Omega_{0,i},\Omega^c}) \le  \sigma_{k_1+1}^2(H_{E_i^0,\Omega_{0,i}}) 
    + \sigma_{k_1+k_2+1}^2(H_{E_i^+,\Omega_{0,i}})
+\sigma_{k_1+k_2+1}^2(H_{E_i^-,\Omega_{0,i}})
    \\ &\le 
\sigma_{k_1+1}^2(H_{C_i,C_i^c})
 +   \sigma_{k_1+1}^2(H_{\Omega_{0,i}^+,E_i^-})
+\sigma_{k_1+1}^2(H_{\Omega_{0,i}^-,E_i^+})
 +\sigma_{k_2+1}^2(H_{\Omega_{0,i}^+,E_i^+})
 +\sigma_{k_2+1}^2(H_{\Omega_{0,i}^-,E_i^-})
      \\ &\le 
      3\varepsilon_{k_1}
 +\sigma_{k_2+1}^2(H_{\Omega_{0,i}^+,E_i^+})
+\sigma_{k_2+1}^2(H_{\Omega_{0,i}^-,E_i^-}).
\end{align*}
Joining this with \eqref{eq:weyl-poinc},
\begin{align}
    \label{eq:weyl-poinc2}
    \sigma_{M+1}^2(H_{\Omega,\Omega^c})
    &\le  
        (\#J +(n_0+3)\#I)\varepsilon_{k_1}
        +\sum_{i\in I}   
        \left(\sigma_{k_2+1}^2(H_{\Omega_{0,i}^+,E_i^+})
        +\sigma_{k_2+1}^2(H_{\Omega_{0,i}^-,E_i^-})\right).
 \end{align}

\textbf{Step 3.} (Concentration for $\Omega_{0,i}^\pm$) 
Now we turn our attention to $H_{\Omega_{0,i}^\pm,E_i^\pm}$.
Let $\delta>0$ to be a parameter to be chosen later. For $i\in I$, write $E_i^\pm=A_i^\pm\cup B_i^\pm$,  where
\begin{align*}
    A_i^\pm&=E_i^\pm\cap \pi_{x^{(i)}}^{-1}\{u\in B_{\sin(\eta_i)}(0): \ u_2\ge g_i(u_1)+\delta\}, \qquad \text{and}
   \\  B_i^\pm&=E_i^\pm\cap \pi_{x^{(i)}}^{-1}\{u\in B_{\sin(\eta_i)}(0): \ g_i(u_1)\le u_2\le g_i(u_1)+\delta\}.
\end{align*}
Take $n=\lceil \log_2(4C_\Omega/\delta)\rceil$ and define the polynomials
\[q_i^{\pm}=\sum_{k=1}^n a_{k,i}^{\pm}x^k,\]
where the coefficients $a_{k,i}^{\pm}$ are as in condition \ref{itiv} in Section~\ref{sec_omega}. Write $U_i^-=[-\tfrac{\eta_i}{2},0]$ and $U_i^+=[0,\tfrac{\eta_i}{2}]$ and notice that
 \begin{align*}
     \|g_i-q^\pm_i\|_{C(U_i^\pm)}
     \le \sum_{k=n+1}^\infty |a_{k,i}^{\pm}x^k|
     \le C_\Omega 2^{-n}\le\frac{\delta}{4}.
 \end{align*}
     Let $v^{(i)},w^{(i)}\in\S^2$ be such that $\pi_{x^{(i)}}(v^{(i)})=e_1$ and $\pi_{x^{(i)}}(w^{(i)})=e_2$. Define the polynomials
    \[p_i^{\pm}(x)= \langle x,w^{(i)}\rangle-q_i^{\pm}\big(\langle x ,v^{(i)}\rangle\big).\]
Observe that for $x\in  \Omega_{0,i}^\pm$,
\[p_i^\pm(x)\le \langle x,w^{(i)}\rangle-g_i\big(\langle x,v^{(i)}\rangle\big)+\frac{\delta}{4}\le\frac{\delta}{4}.\]
Similarly, for $x\in A_i^\pm$,
\[p_i^\pm(x)\ge \langle x,w^{(i)}\rangle-g_i\big(\langle x,v^{(i)}\rangle\big)-\frac{\delta}{4}\ge\frac{ 3\delta}{4}.\]
By \ref{itiv}, $|q_i^{\pm}(x) |\le C_\Omega$ for $|x|\le \eta_i/2$.
So
\begin{align*}
       p_i^\pm(\Omega_{0,i}^{\pm})\subseteq \big[-2C_\Omega, \tfrac{\delta}{4}\big], \qquad \text{and} \qquad   p_i^\pm(A_i^\pm)\subseteq \big[\tfrac{3\delta}{4}, 2C_\Omega\big].
   \end{align*}
   The second inclusion makes sense whenever $\delta\le 8C_\Omega/3$,  but this is not a real requirement. Indeed, if $\delta>8C_\Omega/3$, then $A_i^\pm=\varnothing$. So, $H_{\Omega_{0,i}^{\pm},A_i^\pm}=0$ and the argument simplifies accordingly. From now on we assume $\delta\le 8C_\Omega/3$, and omit the details for larger $\delta$.
   
 Since $v^{(i)}$ and $w^{(i)}$ are orthonormal, by Proposition \ref{propconc},
\begin{align}\label{eqpm2-v3}
      \sigma_{k_2+1}^2(H_{\Omega_{0,i}^{\pm},E_i^\pm})&
      \le \sigma_{k_2+1}^2(H_{\Omega_{0,i}^{\pm},A_i^\pm}) + \|H_{\Omega_{0,i}^{\pm},B_i^\pm}\|^2 \notag
      \\ & 
      \le
          4 \exp\left(-\frac{2\pi^2 k_2}{2(2L+1)(n +1)\log\big(\tfrac{64 C_\Omega  }{\delta}\big)}\right)
         + \int_{B_i^\pm} \int_{\S^2} |K_L(x,y)|^2 d\sigma(x) d\sigma(y) \notag 
      \\ & 
      \le 4 \exp\left(-\frac{2\pi^2 k_2}{2(2L+1)(n+1)\log\big(\tfrac{64 C_\Omega  }{\delta}\big)}\right) + \eta_i\delta L^2 , 
    \end{align}
    provided that $2(2L+1)(n +1) \big| k_2.$

\textbf{Step 4.} (Conclusion) Substituing \eqref{eq:boundI} and 
\eqref{eqpm2-v3} into \eqref{eq:weyl-poinc2} gives
\begin{gather*}
    \sigma_{M+1}^2(H_{\Omega,\Omega^c})\le C|\partial\Omega|L^2 \delta
    +\frac{C|\partial\Omega| }{\alpha_\Omega} \left( \varepsilon_{k_1}+4 \exp\Big(-\frac{2\pi^2 k_2}{2(2L+1)(n +1)\log\big(\tfrac{64 C_\Omega  }{\delta}\big)}\Big)\right),
   \notag
\end{gather*}
where $C\ge 1$ is an absolute constant.
Take
\begin{align*}
    \delta&= \frac{\varepsilon}{6C|\partial\Omega|L^2},
    \\ k_1 &= \left\lceil C L  \log^2\left(\frac{6 C|\partial\Omega|  L }{\alpha_\Omega\varepsilon}  \right)\right\rceil, \qquad \text{and}
    \\ k_2 &= 2(2L+1)\left(n+1\right) \left\lceil \log\left(\frac{64C_\Omega}{\delta}\right)\log\left(
    \frac{6C|\partial\Omega|}{\alpha_\Omega\varepsilon}\right)\right\rceil.
\end{align*}
(If $\delta>8C_\Omega/3$, we take $k_2=0$ instead.) Applying Proposition \ref{thm:concentration-cap}, we get
\begin{align*}
    \sigma_{M+1}^2(H_{\Omega,\Omega^c})\le \frac{\varepsilon}{2}< \varepsilon(1-\varepsilon).
\end{align*}
From \eqref{eq:eigen_num}, \eqref{eq:boundI} and the fact that $n=\lceil    \log_2(4C_\Omega/\delta)\rceil$,
\begin{gather*}
    M\lesssim \frac{|\partial\Omega| L}{\alpha_\Omega} \log^3\left(\frac{C_\Omega|\partial\Omega| L }{\alpha_\Omega \varepsilon}  \right).
\end{gather*}
The result follows by noting that there is an injective mapping $m:\N\to\N$ such that 
\begin{gather*}
    \sigma_k^2(H_{\Omega,\Omega^c})=\lambda_{k}(T_{\Omega,L}-T_{\Omega,L}^2)=\lambda_{m(k)}(T_{\Omega,L})-\lambda_{m(k)}(T_{\Omega,L})^2. \qedhere
\end{gather*}
\end{proof}

A bound for the index $n$ below which $\lambda_n\ge 1/2$ is derived in the proof of \cite[Theorem 1.5]{abpero17}, see also \cite{abro17}. We shall use the formulation from \cite[Lemma 5.3]{MaRoSp} to prove the following.

\begin{lemma}\label{lemeig}
  For any trace class operator $T$ with $0\le T\le 1$, and $0<\varepsilon<\tfrac{1}{2}$, if 
  \begin{align}
      \label{eq:rangen-1}
      1\le n\le \left\lceil\tr(T)\right\rceil - \max\{2\left\lceil\tr(T-T^2)\right\rceil,1\} -  \#\big(\sigma(T)\cap (\varepsilon,1-\varepsilon)\big),
  \end{align}
  then,
  \[1-\lambda_n\le\varepsilon.\]
\end{lemma}
\begin{proof}
     From \cite[Lemma 5.3]{MaRoSp},
    \[\lambda_n\ge \frac{1}{2},\qquad 1\le n\le \left\lceil\tr(T)\right\rceil - \max\{2\tr(T-T^2),1\}.\]
    Assume that $\lambda_n<1-\varepsilon$ for $n$ satisfying \eqref{eq:rangen-1}. Then  we must have
    \[\lambda_k\in \sigma(T)\cap (\varepsilon,1-\varepsilon),\]
    for every
    \[n \le k\le \left\lceil\tr(T)\right\rceil - \max\{2\left\lceil\tr(T-T^2)\right\rceil,1\} .\]
    This cannot hold since
    \begin{align*}
        \#\big(\sigma(T)\cap (\varepsilon,1-\varepsilon)\big)&\ge \left\lceil\tr(T)\right\rceil - \max\{2\left\lceil\tr(T-T^2)\right\rceil,1\}-n+1
        \\ &\ge\#\big(\sigma(T)\cap (\varepsilon,1-\varepsilon)\big)+1.\qedhere
    \end{align*}

\end{proof}

  It remains to prove Corollary~\ref{coreig}. 
  
    \begin{proof}[Proof of Corollary~\ref{coreig}]
    Take $T=T_{\Omega,L}$ in Lemma~\ref{lemeig} and recall the upper bound on  $\#(\sigma(T)\cap (\varepsilon,1-\varepsilon))$ from Theorem~\ref{thm:concentration-intro}. The result follows from an application of  \cite[Lemma~5.1]{MaRoSp} which yields  
    \begin{gather*}
    \max\big\{2\left\lceil\tr(T_{\Omega,L}-T_{\Omega,L}^2)\right\rceil,1\big\}
    \leq  C\, \frac{L|\partial\Omega|}{\alpha_\Omega}\,\log^3\left(\frac{e LC_\Omega |\partial \Omega| }{\alpha_\Omega   }\right).
    \qedhere
    \end{gather*}
    \end{proof}

\section{More details on AI use}\label{sec_ai_more}
The entirety of the research and the first complete draft were done without using AI. We did use AI tools --- specifically, Claude Opus 5.5 (Anthropic) and GPT 6.3 Astra (OpenAI) --- to proofread the manuscript, which led to the correction of a number of small inaccuracies and typos, and the inclusion of a few additional references. Worth mentioning is that AI review spotted that, in our original write-up, the process $X^{(2)}$ in Proposition~\ref{proplow2} was not well-defined and suggested adding the extra component $Y$ to the processes. Additionally, the code used to produce Figure~\ref{fig:africa} was written with AI. We did not try to improve our results using AI and rejected a number of technical suggestions, which, we feel, would have made the manuscript more precise but
less readable.

\section*{Acknowledgements}
This research was funded by the Austrian Science Fund (FWF)  10.55776/Y1199 (J.L.R., and M.S.)  and 10.55776/PAT1384824 (F.M. and M.S.).  F.M. was also supported by the EPSRC UKRI/EP/C003286/1.
 For open
access purposes, the authors have applied a CC BY public copyright license to any author-accepted manuscript
version arising from this submission.

\bibliographystyle{abbrv}
\bibliography{sphere}
 
\end{document}